\documentclass[12pt,reqno]{amsart}
\usepackage{lmodern,amsmath,amsthm,amssymb,mathtools,mathrsfs}
\usepackage[margin=2.45cm]{geometry}
\usepackage{microtype,enumitem,booktabs,array}
\usepackage[colorlinks=true,linkcolor=blue,citecolor=blue,urlcolor=blue]{hyperref}

\numberwithin{equation}{section}

\setlist{nosep,leftmargin=*}

\newtheorem{theorem}{Theorem}[section]
\newtheorem{proposition}[theorem]{Proposition}
\newtheorem{lemma}[theorem]{Lemma}

\theoremstyle{definition}

\theoremstyle{remark}
\newtheorem{remark}[theorem]{Remark}

\DeclareMathOperator{\reg}{reg}
\DeclareMathOperator{\Ind}{Ind}
\DeclareMathOperator{\imn}{imn}
\DeclareMathOperator{\sd}{sd}
\DeclareMathOperator{\lk}{lk}
\DeclareMathOperator{\Tot}{Tot}
\DeclareMathOperator{\Tor}{Tor}

\newcommand{\HH}{\widetilde H}
\newcommand{\NN}{\mathbb Z_{\ge0}}
\newcommand{\m}{\mathfrak m}
\newcommand{\rh}{\rho_K}
\newcommand{\sg}{\sigma_K}
\newcommand{\aq}{\alpha_{K,q}}
\newcommand{\bq}{\beta_{K,q}}
\newcommand{\Sig}{\mathcal{S}}
\newcommand{\mix}{\mu_K}
\newcommand{\void}{\emptyset_{\mathrm{void}}}
\newcommand{\bs}{\backslash}

\title{\textbf{Regularity Formula for Powers of Edge Ideals}}
\author{L.A. Dupont Garc\'{\i}a}
\address{Faculty of Mathematics, Universidad Veracruzana, Xalapa, Veracruz, Mexico}
\email{ldupont@uv.mx}
\author{J. Mart\'{\i}nez-Bernal}
\address{Department of Mathematics, Cinvestav-IPN, A.P. 14-740, 07000, Mexico City}
\email{jmb@math.cinvestav.mx}
\thanks{The second author was supported by SNII-M\'exico}
\date{\today}

\begin{document}

\maketitle

\begin{abstract}
Let \(I\) be the edge ideal of a simple graph \(G\) with at least one edge. We determine the regularity of its ordinary powers, their integral closures, and its symbolic powers by the formula 
\(\reg I^q=\reg\overline{I^q}=\reg I^{(q)}=\max\{q+\rh(G),\,2q+\sg(G)\}\) 
for all \(q\geq 1\), where \(K\) denotes the base field, \(\rh(G):=\reg I(G)-1\) and \(\sg(G):=\max\{\rh(G\bs N[e]):e\in E(G)\}\). As one of the applications of this formula, it follows that \(\reg(I^n)\) has an asymptotic linear behavior with eventual constant \(\sg(G)\) and stabilization threshold \(\rh(G)-\sg(G)\). In particular, it proves the conjectures of Minh and of Minh-Vu (gap-free case), the Banerjee-Beyarslan-H\`a upper bound, and the Kumar-Kumar comparison question.
\end{abstract}



\section{Introduction and main results}

\subsection{} Let \(G\) be a simple graph, \(K\) a field, \(S_G=K[x_v:v\in V(G)]\), and \(I(G)=(x_ux_v:uv\in E(G))\). The \(q\)th \emph{symbolic power} of \(I(G)\) is defined as \(I(G)^{(q)}:=\bigcap\{P^q:P\in \text{Ass } I(G)\}\). Recall that for a nonzero proper ideal \(J\), one has that \(\reg J=\reg(S_G/J)+1\). Our aim here is to obtain a common regularity formula for the ideals
\[
I(G)^q\ \ \subseteq\ \ \overline{I(G)^q}\ \ \subseteq\ \ I(G)^{(q)}, \quad(q\ge1)
\]
where the bar denotes integral closure and the superscript parentheses symbolic power. These ideals are denoted by \(A_q,B_q,S_q\), respectively. In addition, for every monomial ideal \(J\), with \(I^q\subseteq J\subseteq I^{(q)}\), we prove that  \(\reg J\ge\reg I^{(q)}\).

The regularity formula proves Minh's ordinary-symbolic conjecture \cite{MVint}; Kumar-Kumar's regularity comparison question \cite{KK}; Banerjee-Beyarslan-H\`a upper bound \cite{BKHsurvey}; and Minh-Vu's gap-free conjecture \cite{MVgap}. It also describes the asymptotic linear behavior of the regularity of the powers of an edge ideal \cite{CHT,Kodiyalam}; and recovers the Nevo-Peeva linearity statement \cite{NP}.  

\subsection{} For a subset \(U\subseteq V(G)\), define \( N_G(U):=\bigcup\{N_G(u):u\in U\}\) and \(N_G[U]:=N_G(U)\cup U\). The \emph{coneighbourhood} of \(U\) is \(V(G)\setminus N_G[U]\) and \(G\bs N_G[U]\) denotes the induced subgraph. Two sets of vertices are \emph{codisjoint} if they are disjoint and no edge joins the two sets. For sets that may intersect, the phrase ``no edge joins the two sets'' does not impose disjointness. Our approach requires of knowing the regularity of the \emph{discrepancy modules} \(S_q/A_q, S_q/B_q, B_q/A_q\), and the homology of its weighted independence complexes. 

\subsection{} For every induced subgraph \(H\), including the empty graph, put
\[
 \rh(H):=\reg(S_H/I(H)).
\]
Thus \(\rh(H)=0\) when \(H\) is edgeless. For a graph \(G\) with at least one edge, define
\[
 \sg(G):=\max\{\rh(G\bs N_G[\{u,v\}]):uv\in E(G)\}.
\]
It should be noted that both \(\rho_K(G)\) and \(\sigma_K(G)\) may depend on the characteristic of the base field \(K\); cf. \cite{Katzman}, \cite[Remark 3.8]{MBPMVB}, \cite{MVint}. The following is our main result:

\begin{theorem}[Regularity formula]\label{thm:universal}
For every simple graph \(G\) with at least one edge, every field \(K\), and \(q\ge1\),
\begin{equation}\label{eq:universal}
 \reg I(G)^q =\reg\overline{I(G)^q} =\reg I(G)^{(q)} =\max\{q+\rh(G),\,2q+\sg(G)\}.
\end{equation}
\end{theorem}

\noindent The proof of this theorem grosso modo consists of two parts: first, we prove the regularity formula just for symbolic powers (Section~\ref{sec:symbolic}), and, second, we show that the ideals \(I^q\), \(\overline{I^q}\) and \(I^{(q)}\) do have the same regularity (Section~\ref{sec:comparison}). To this end, we will first compute the regularity of the \emph{discrepancy modules} \(S_q/A_q\), \(S_q/B_q\) and \(B_q/A_q\).

\subsection{} Write \(Q_q:=S_q/A_q\), \(R_q:=S_q/B_q\), \(N_q:=B_q/A_q\). Let \(\mathcal{C}_q(G)\) be the set of induced odd cycles of length at most \(2q-1\), and let \(\mathcal{P}_q(G)\) be the set of pairs of vertex-disjoint induced odd cycles which are codisjoint and have total length at most \(2q\). Define
\begin{align}
 \aq(G)&=\max\{\rh(G\bs N_G[V(C)]):C\in\mathcal{C}_q(G)\},\label{eq:alphadef}\\
 \bq(G)&=\max\{\rh(G\bs N_G[V(C_1)\cup V(C_2)]):\{C_1,C_2\}\in\mathcal{P}_q(G)\}.\label{eq:betadef}
\end{align}
A maximum over the empty family is \(-\infty\) and \(\reg0=-\infty\). The following are important auxiliary formulas, which are proved in Sections \ref{sec:upper} and \ref{sec:discrepancylower}:

\begin{theorem}[Discrepancy regularity formulas]\label{thm:discrepancies}
For every simple graph \(G\), every field \(K\), and every \(q\ge1\), 
\begin{align}
 \reg Q_q(G)&=\reg R_q(G)=2q-1+\aq(G),\label{eq:QBmain}\\
 \reg N_q(G)&=2q+\bq(G).\label{eq:Nmain}
\end{align}
Furthermore,
\[
 \mathcal{C}_q(G)=\emptyset\Leftrightarrow Q_q=R_q=0
 \quad\text{ and }\quad
 \mathcal{P}_q(G)=\emptyset\Leftrightarrow N_q=0.
\]
\end{theorem}

These vanishing criteria have classical antecedents. The odd-cycle criterion for \(Q_q=0\) goes back to Simis-Vasconcelos-Villarreal \cite[Lemma 5.8 and Thm. 5.9]{SVV}. We also cite \cite[Lemma 3.10]{RTY} for its precise fixed-exponent formulation and the correction noted there to the earlier argument. The normalization generators in \cite[Thm. 2.10]{MVint} account for the role of pairs of odd cycles in \(N_q\). A discrepancy quotient and a short exact sequence already yield the comparison for cycles in \cite[Thm. 5.3]{Gu}; the argument below requires strict discrepancy bounds for arbitrary graphs. The gap-free specialization is
\[
 \reg I(G)^q=\reg I(G)^{(q)}=\max\{2q,\reg I(G)+q-1\}.
\]
For \(q\ge2\), this is the formula in the gap-free conjecture of Minh and Vu \cite[Conjecture A]{MVgap}.
The second- and third-power gap-free formulas were proved in \cite[Thm. 1.3]{MVgap}.

\section{Homological conventions}\label{sec:prelim}

\subsection{} All simplicial homology and cohomology are reduced, augmented, and taken over \(K\). We distinguish the void complex \(\void\), whose chain complex is zero, from the unit complex \(\{\emptyset\}\), whose reduced homology is \(K\) in degree \(-1\). The full simplex on the set \(X\) is denoted by \(2^X\), including \(2^\emptyset=\{\emptyset\}\). For a (simplicial) complex \(\Gamma\), its \emph{induced subcomplex} on \(W\) is \(\Gamma[W]:=\{F\in\Gamma:F\subseteq W\}\). A complex is \emph{acyclic} if all its reduced homology groups vanish. Thus the void complex is acyclic and the unit is not. A cone has an apex vertex and is acyclic.
We retain the unit under barycentric subdivision. For \emph{joins} we use 
\begin{equation}\label{eq:join}
 \HH_j(L*M;K)\cong
 \bigoplus_{r+s=j-1}\HH_r(L;K)\otimes_K\HH_s(M;K).
\end{equation}
An \emph{induced matching} is a collection of disjoint edges whose endpoints induce no additional edges; its maximum cardinality is denoted by \(\imn(G)\). A graph is \emph{gap-free} if it has no \(2K_2\) as induced subgraph. The relative homological framework is the Hochster-Takayama formula for monomial quotients of H\`a-Minh \cite[Thm. 3.2]{HM}.

\subsection{} For a simple graph \(G\), let \(\Ind(G)\) denote the \emph{independence complex} of \(G\); i.e. faces of \(\Ind(G)\) are the vertex independent sets of \(G\). Hochster's formula \cite{Hochster} gives
\begin{equation}\label{eq:hochster}
 \rh(G)=
 \max\{j+1:\HH_j(\Ind(G[W]);K)\ne0, W\subseteq V(G)\}.
\end{equation}
In particular, \(\rh\) is monotone under induced subgraphs and additive under disjoint unions. 

The homological statements underlying the regularity formula are useful separately. For the weighted independence complex \(\Sig_t(G,a)\), defined in Section~\ref{sec:patterns}, Theorem~\ref{thm:positive} proves that, for positive integral weights,
\[
 \HH_j(\Sig_t(G,a);K)\ne0\quad\Rightarrow\quad j\le |a|-2t+\imn(G)-1.
\]
If \(|a|<2t\), the complex is acyclic. Theorem~\ref{thm:mixed} extends this to nonnegative weights by replacing \(\imn(G)\) with the mixed invariant \(\mix(G,a)\) of Section~\ref{sec:mixed}. Remark~\ref{rem:positivesharp} gives equality with positive weight budget, while Remark~\ref{rem:zeroweights} explains why zero weights require a different invariant.

\subsection{} For a monomial ideal \(J\subseteq S_G\) and a multidegree \(\gamma\in\mathbb Z^{V(G)}\), put
\(\eta=\{v:\gamma_v<0\}\) and define
\[
 \Delta_\gamma(J):= \{F\subseteq V(G)\setminus\eta: x^\gamma\notin J S_G[x_v^{-1}:v\in F\cup\eta]\}.
\]
The multigraded form of the \v{C}ech complex, or Takayama's formula \cite{Takayama}, identifies the dimensions of
\begin{equation}\label{eq:takayama}
 H^i_{\m}(S_G/J)_\gamma
 \quad\hbox{and}\quad
 \HH_{i-|\eta|-1}(\Delta_\gamma(J);K).
\end{equation}
Here \(|\gamma|=\sum_v\gamma_v\). We also use
\begin{equation}\label{eq:reglocal}
 \reg M=\max\{|\gamma|+i:H^i_{\m}(M)_\gamma\ne0\}
       =\max\{|b|-j:\Tor_j^{S_G}(M,K)_b\ne0\}.
\end{equation}

\subsection{} For \(a\in\NN^{V(G)}\), let \(\nu_a(G)\) be the maximum number of edges in a multiset whose incidences at \(v\) are at most \(a_v\). Let \(\nu_a^*(G)\) be the same maximum with nonnegative real edge multiplicities, and let
\(\tau_a(G)=\min\{a(C):C\text{ is a vertex cover of }G\}\), where \(a(U)=\sum_{v\in U}a_v\). We sometimes call \(|a|\) the \emph{total weight} or \emph{mass} of \(a\); it is always a nonnegative integer here. The signed sum \(|\gamma|\) in \eqref{eq:reglocal} is a different convention for arbitrary integer multidegrees. The membership tests are
\begin{equation}\label{eq:orders}
\begin{split}
 x^a\in A_q&\ \Leftrightarrow\ \nu_a\ge q,\\
 x^a\in B_q&\ \Leftrightarrow\ \nu_a^*\ge q,\\
 x^a\in S_q&\ \Leftrightarrow\ \tau_a\ge q.
\end{split}
\end{equation}
The first is divisibility by a product of \(q\) edges. For the second, the Newton-polyhedron characterization of integral closure \cite[Prop. 1.4.6]{SH} applies to \(\operatorname{NP}(I^q)=q\operatorname{NP}(I)\). Membership is exactly the existence of nonnegative real edge multiplicities, of total weight at least \(q\), whose incidences are bounded by \(a\). If feasible, such multiplicities can be chosen rational; clearing denominators gives \((x^a)^m\in I^{qm}\) for some positive integer \(m\). Conversely, the Newton-polyhedron criterion gives such an assignment from integral dependence. The third follows from \(S_q=\bigcap_C(x_v:v\in C)^q\), with
\(C\) running over all the minimal vertex covers. Thus \(\nu_a\le\nu_a^*\le\tau_a\). All three orders may be computed after deleting the zero-capacity vertices. This observation does not permit deletion of those vertices from a homology complex.

\begin{lemma}[Induced restriction]\label{lem:restriction}
Let \(H=G[W]\). For \(L\in\{A,B,T,Q,R,N\}\),
\[
 \reg L_q(H)\le\reg L_q(G).
\]
If \(J\) is any monomial ideal with \(A_q(G)\subseteq J\subseteq S_q(G)\), then \(J_W:=J\cap S_W\) lies between \(A_q(H)\) and \(S_q(H)\) and \(\reg J_W\le\reg J\).
\end{lemma}
\begin{proof}
In multidegrees supported on \(W\), matching capacities outside \(W\) are zero. A cover of \(H\) extends to a cover of \(G\) by adding \(V(G)\setminus W\) at zero cost; the intersection with \(W\) of a cover of \(G\) covers \(H\). Therefore the three orders, the ideal components, and the discrepancy components agree in these
multidegrees, with their multiplication maps in the variables of \(W\).

In the component of a Koszul complex of multidegree \(b\) supported on \(W\), a variable outside \(W\) would require a negative coordinate in the underlying monomial module. Its term is consequently zero. All other terms and differentials are those of the Koszul complex over \(S_W\). Thus the corresponding multigraded Betti numbers agree. Formula~\eqref{eq:reglocal} proves each regularity inequality.
\end{proof}

\begin{proposition}[A lower bound for every intermediate monomial ideal]\label{prop:commonlower}
If \(G\) has at least one edge and \(A_q(G)\subseteq J\subseteq S_q(G)\), where \(J\) is a monomial ideal, then
\begin{equation}\label{eq:commonlower}
 \reg J\ge\max\{q+\rh(G),\,2q+\sg(G)\}.
\end{equation}
\end{proposition}
\begin{proof}
By \eqref{eq:hochster}, choose \(W\) such that \(\HH_{\rh(G)-1}(\Ind(G[W]);K)\ne0\). Since \(G\) has an edge, \(\rh(G)\ge1\) and \(W\ne\emptyset\). The graph \(G[W]\) must have an edge: otherwise its independence complex would be a nonempty simplex, contradicting the chosen homology. Hence \(J_W\) is a nonzero proper ideal, so converting quotient regularity to ideal regularity below is legitimate. Choose \(v\in W\), put \(H=G[W]\), and set \(a=(q-1)e_v\). A face containing an edge localizes \(A_q(H)\) to the unit ideal. For every independent \(X\subseteq W\), there is a minimal cover disjoint from \(X\), and its \(a\)-weight is at most \(q-1\).
Hence \(x^a\) is outside the localization of \(S_q(H)\), and is therefore outside that of \(J_W\). It follows that \(\Delta_a(J_W)=\Ind(H)\). By \eqref{eq:takayama}, \(H^{\rh(G)}_{\m_W}(S_W/J_W)_a\ne0\). The contribution to the regularity of the ideal is \((q-1)+\rh(G)+1=q+\rh(G)\). Apply Lemma~\ref{lem:restriction}.

For the other term choose an edge \(uv\) realizing \(\sg(G)=d\) and a set \(W_0\) in its coneighbourhood with
\(\HH_{d-1}(\Ind(G[W_0]);K)\ne0\). For \(d=0\), choose \(W_0=\emptyset\). The induced graph on \(\{u,v\}\cup W_0\) is \(K_2\sqcup G[W_0]\). Give to \(u,v\) weight \(q-1\) each and give to \(W_0\) weight zero. Every minimal cover of this disjoint union contains precisely one endpoint of \(uv\) and has weight \(q-1\). The same localization argument identifies the degree complex of the restricted intermediate ideal with
\[
 \Ind(K_2\sqcup G[W_0])=S^0*\Ind(G[W_0]).
\]
Its homology in degree \(d\) is nonzero. The ideal contribution is \(2(q-1)+(d+1)+1=2q+d\). Induced restriction again finishes the proof.
\end{proof}

\begin{lemma}[Bounds for the edge invariant]\label{lem:sigma}
For every graph \(G\) with at least one edge,
\[
 \imn(G)-1\le\sg(G)\le\rh(G)-1.
\]
If \(H\) is an induced subgraph with at least one edge, then \(\sg(H)\le\sg(G)\). Moreover \(\sg(G)=0\) if and only if \(G\) is gap-free.
\end{lemma}
\begin{proof}
For every edge \(uv\), the induced graph on its endpoints and their coneighbourhood is \(K_2\sqcup(G\bs N[\{u,v\}])\). Additivity and induced monotonicity of \(\rh\) give \(1+\rh(G\bs N[\{u,v\}])\le\rh(G)\). For an induced matching of size \(m=\imn(G)\), choose one of its edges. The other \(m-1\) edges lie as an induced matching in its coneighbourhood; Hochster's formula gives
\(\sg(G)\ge m-1\ge0\). The coneighbourhood of an edge in \(H\) is induced in the corresponding coneighbourhood in \(G\), proving monotonicity. Finally, such a coneighbourhood has an edge exactly when the
original edge belongs to an induced \(2K_2\). An edgeless graph has quotient regularity zero, whereas a graph with an edge has quotient regularity at least one.
\end{proof}

\section{A blocking-pattern lemma}\label{sec:patterns}

\subsection{} For \(a\in\NN^{V(G)}\), the weight of a set \(U\subseteq V(G)\) is \(a(U)=\sum_{v\in U}a_v\), and its total weight is \(A=|a|=a(V(G))\). Define
\[
 \alpha_a(G)=\max_{W\in\Ind(G)}a(W),\qquad
 \Sig_t(G,a)=\langle W\in\Ind(G):a(W)\ge t\rangle
 \quad(t\in\mathbb Z).
\]
We call \(t\) the level of this weighted independence complex. The angle brackets mean the simplicial complex generated by the displayed independent sets: a face need not itself have weight at least \(t\), but must be contained in an independent set of that weight. Thus \(\Sig_t(G,a)\) is void for \(t>\alpha_a(G)\), and
equals \(\Ind(G)\) for \(t\le0\). Weights on induced subgraphs always mean restrictions of \(a\).

\subsection{} For an independent set \(X\), put
\[
 H_X=G\bs N[X],\quad h_X=\alpha_a(H_X),\quad
 f(X)=a(X)+h_X,\quad \ell(X)=a(N(X))-a(X).
\]
The number \(f(X)\) is the largest weight of an independent set containing \(X\). In particular, \(X\in\Sig_t(G,a)\) if and only if \(f(X)\ge t\). When this holds, there is an identity of complexes
\begin{equation}\label{eq:weightedlink}
 \lk_{\Sig_t(G,a)}X
 =\Sig_{t-a(X)}(H_X,a|_{V(H_X)}).
\end{equation}
Indeed an independent set containing \(X\) has the form \(X\sqcup U\), with \(U\) independent in \(H_X\); its weight is at least \(t\) precisely when \(a(U)\ge t-a(X)\). Applying this observation to all independent extensions of a proposed link face proves \eqref{eq:weightedlink}.

\begin{lemma}[Attaching a cone]\label{lem:attach}
Let \(L\subseteq\Gamma_0\) be nonvoid simplicial complexes, let \(v\) be a new vertex, and put
\(\Gamma_1=\Gamma_0\cup(v*L)\). Then
\[
 \HH_j(\Gamma_1,\Gamma_0;K)\cong\HH_{j-1}(L;K).
\]
If \(\Gamma_0\) has no reduced homology above degree \(b\) and \(L\) has none above degree \(b-1\), then \(\Gamma_1\) has none above degree \(b\). If \(\Gamma_0\) and \(L\) are acyclic, so is \(\Gamma_1\).
\end{lemma}
\begin{proof}
The relative augmented chain complex has as its basis the faces containing \(v\). Removing \(v\) identifies it, with the usual orientation signs, with the reduced chain complex of \(L\) shifted by one. The homology isomorphism and the assertions follow from the long exact sequence of the pair. This argument includes
\(L=\{\emptyset\}\): attaching its cone adds an isolated vertex.
\end{proof}

\begin{lemma}[Blocking patterns]\label{lem:patterns}
Suppose \(a\in\NN^{V(G)}\), \(X\ne\emptyset\) is independent, and \(t\) is an integer with
\(f(X)<t\le\alpha_a(G)\). Put \(d=t-f(X)\ge1\). Then \(L=\Sig_t(G,a)[X]\) is a cone, or
\[
 \ell(X)\ge d,\qquad
 \HH_j(L;K)=0\quad\text{for }j>\ell(X)-d-1.
\]
In the second case, if \(L\ne\{\emptyset\}\), its realization is homotopy equivalent to a simplicial complex of dimension at most \(\ell(X)-d-1\). In the cone alternative no inequality for \(\ell(X)\) is asserted;
the conclusion used below is that a cone is acyclic.
\end{lemma}
\begin{proof}
Write \(H=G\bs N[X]\) and \(h=\alpha_a(H)\). Thus \(t=a(X)+h+d\). The complex \(L\) contains the empty face,
because \(t\le\alpha_a(G)\), but does not contain \(X\). For each facet \(\mathcal{F}_i\) of \(L\), choose an independent set \(W_i\) of weight at least \(t\) containing \(\mathcal{F}_i\). The maximality of \(\mathcal{F}_i\) in \(L\) forces \(W_i\cap X=\mathcal{F}_i\). Decompose
\[
 W_i=\mathcal{F}_i\sqcup U_i\sqcup R_i,\qquad
 U_i\subseteq N(X),\qquad R_i\subseteq V(H),
\]
and put \(D_i=X\setminus \mathcal{F}_i\). These nonempty sets are the blocking patterns. They satisfy
\begin{equation}\label{eq:patternexact}
 D_i=N(U_i)\cap X\ne\emptyset.
\end{equation}
The inclusion from right to left follows from the independence of \(W_i\). Conversely, if a vertex of \(D_i\) had no neighbour in \(U_i\), it could be added to \(W_i\): it has no neighbours in \(\mathcal{F}_i\subseteq X\) or in \(R_i\subseteq V(H)\). The resulting independent set would still have weight at least \(t\), contradicting
the maximality of \(\mathcal{F}_i\).

Since \(a(\mathcal{F}_i)=a(X)-a(D_i)\), the weight condition gives
\begin{equation}\label{eq:patternlower}
 a(U_i)+a(R_i)\ge h+d+a(D_i).
\end{equation}
The set \(R_i\) is independent in \(H\), so \(a(R_i)\le h\). Consequently
\begin{equation}\label{eq:patternfirst}
 a(U_i)\ge d+a(D_i).
\end{equation}
This estimate supplies the first term in the counting argument below.

If \(U'\subseteq U_i\) and \(D'=N(U')\cap X\subsetneq D_i\), then
\begin{equation}\label{eq:patternupper}
 a(U')+a(R_i)\le h+d-1+a(D').
\end{equation}
Indeed, the reverse inequality with \(h+d\) would make \((X\setminus D')\sqcup U'\sqcup R_i\) an independent set of weight at least \(t\), meeting \(X\) in a proper superset of \(\mathcal{F}_i\). The strict upper bound becomes \eqref{eq:patternupper} because the weights are integers. The same residual set \(R_i\) appears in \eqref{eq:patternlower} and \eqref{eq:patternupper}.

If \(\bigcup_iD_i\ne X\), choose a vertex outside this union. It belongs to every facet \(\mathcal{F}_i\), so \(L\) is a cone with that vertex as apex. We therefore assume \(\bigcup_iD_i=X\). Choose a sequence
\(D_{i_1},\ldots,D_{i_m}\) whose union is \(X\) and in which each term adds a vertex to the union of its predecessors. The first contribution satisfies \(a(U_{i_1})\ge d+a(D_{i_1})\) by \eqref{eq:patternfirst}. For \(j\ge2\), put
\[
 V_{j-1}=\bigcup_{\nu<j}U_{i_\nu},\qquad
 P_{j-1}=\bigcup_{\nu<j}D_{i_\nu},\qquad
 U'=U_{i_j}\cap V_{j-1}.
\]
The pattern \(D'=N(U')\cap X\) is contained in \(D_{i_j}\cap P_{j-1}\). It is therefore proper in \(D_{i_j}\).
Subtracting \eqref{eq:patternupper} from \eqref{eq:patternlower}, for this \(i_j\) and \(U'\), yields
\[
 \begin{split}
 a(U_{i_j}\setminus V_{j-1})
 &\ge1+a(D_{i_j})-a(D')\\
 &\ge1+a(D_{i_j}\setminus P_{j-1}).
 \end{split}
\]
The sets counted on the left are disjoint subsets of \(N(X)\); the new parts of the patterns on the right partition \(X\). Summing gives
\begin{equation}\label{eq:patternlength}
 a(N(X))\ge d+a(X)+m-1,\qquad
 m\le\ell(X)-d+1.
\end{equation}
A sequence of this kind exists because the patterns cover \(X\). Since \(m\ge1\), we obtain \(\ell(X)\ge d\).
If \(L=\{\emptyset\}\), its only reduced homology is in degree \(-1\), which is at most \(\ell(X)-d-1\). This settles the unit case.

Now suppose \(L\ne\{\emptyset\}\). Its facets \(\mathcal{F}_i\) are nonempty, and the closed simplices \(|2^{\mathcal{F}_i}|\) form a finite cover of \(|L|\). In the common geometric realization,
\[
 \bigcap_{i\in J}|2^{\mathcal{F}_i}|
 =\left|2^{\bigcap_{i\in J}\mathcal{F}_i}\right|.
\]
This intersection is empty when \(\bigcap_{i\in J}\mathcal{F}_i=\emptyset\); otherwise it is a nonempty simplex and hence contractible. The nerve theorem for covers by subcomplexes \cite[Thm. 10.6(i)]{Bjorner} therefore gives a homotopy equivalence between \(|L|\) and the nerve \(\mathcal{N}\). Its nonempty faces are exactly
\[
 \emptyset\ne J\subseteq\{1,\ldots,r\},
 \qquad \bigcup_{i\in J}D_i\ne X.
\]

Let \(\mathcal{U}\) be the inclusion poset of nonempty proper subsets of \(X\) that are unions of one or more patterns. On the nonempty face poset of \(\mathcal{N}\), define
\[
 u(J)=\bigcup_{i\in J}D_i,\qquad
 v(U)=\{i:D_i\subseteq U\}.
\]
Both maps preserve order. The definition of \(\mathcal{U}\) ensures that \(v(U)\) is nonempty and is a face of \(\mathcal{N}\), and that
\[
 u(v(U))=U,\qquad J\subseteq v(u(J)).
\]
The second relation gives an order homotopy between the identity and \(vu\): on the product with the two-element chain \(\{0<1\}\), use \((J,0)\mapsto J\) and \((J,1)\mapsto v(u(J))\). It follows that the order complexes of these two posets are homotopy equivalent. The first is the barycentric subdivision of \(\mathcal{N}\).

It remains to bound chains in \(\mathcal{U}\). Given \(U_1\subsetneq\cdots\subsetneq U_c\), choose a pattern
contained in \(U_1\), and, for each \(j\ge2\), a pattern contained in \(U_j\) but not in \(U_{j-1}\).
Such a choice is possible because \(U_j\) is a union of patterns. Each chosen pattern adds a vertex. Their union is contained in \(U_c\ne X\), so they can be extended to a sequence covering \(X\), with at least one further pattern. Equation \eqref{eq:patternlength} gives \(c+1\le\ell(X)-d+1\), hence \(c-1\le\ell(X)-d-1\). Thus the order complex of \(\mathcal{U}\) has the required dimension. Homotopy invariance proves the homology bound.
\end{proof}

\begin{lemma}[Insertion in a barycentric subdivision]
\label{lem:vertexinsertion}
Let \(\Delta\subseteq\Gamma\) be nonvoid simplicial complexes. Starting with \(\sd\Delta\), insert the nonempty faces of \(\Gamma\setminus\Delta\), regarded as vertices of \(\sd\Gamma\), in decreasing order of cardinality. At the insertion of a face \(X\), the part of its link already present is
\begin{equation}\label{eq:insertionlink}
 \sd(\Delta[X])*\sd(\lk_\Gamma X).
\end{equation}
The insertion attaches a cone on \eqref{eq:insertionlink}. Consequently, if \(\Delta\) has no reduced homology above \(b\) and every link in \eqref{eq:insertionlink} has none above \(b-1\), then \(\Gamma\) has none above \(b\). If \(\Delta\) and all these links are acyclic, then \(\Gamma\) is acyclic.
\end{lemma}
\begin{proof}
At each stage use the order complex of the subposet consisting of the faces of \(\Delta\) and the new faces already inserted. A proper subface of \(X\) is present exactly when it belongs to \(\Delta\), since smaller new faces have not yet been inserted. These lower vertices form the nonempty face poset of \(\Delta[X]\). No superface of \(X\) belongs to \(\Delta\); otherwise its subface \(X\) would belong to \(\Delta\). All strict superfaces of \(X\) in \(\Gamma\) have already been inserted, and \(Y\mapsto Y\setminus X\) identifies their poset with the nonempty face poset of \(\lk_\Gamma X\). Each lower vertex is below every upper vertex. Therefore the chains comparable with \(X\) form exactly the join \eqref{eq:insertionlink}, and all new chains are its cone with apex \(X\). The convention that subdivision retains \(\{\emptyset\}\) covers empty lower or upper posets.
The assertions now follow by repeated application of Lemma~\ref{lem:attach}.
\end{proof}

\begin{remark}[A sharp blocking pattern]\label{rem:blockingexample}
Let \(G\) be the path \(v_1-v_2-v_3-v_4-v_5-v_6\), give every vertex weight one, and take \(X=\{v_2,v_5\}\) and \(t=3\). Then \(H_X=\emptyset\), \(f(X)=2\), \(d=1\), and \(\ell(X)=4-2=2\). The set \(X\) is maximal independent but has weight less than \(\alpha_a(G)=3\). Each of its vertices extends to a maximum: use
\[
 W_1=\{v_2,v_4,v_6\},\qquad
 W_2=\{v_1,v_3,v_5\}.
\]
Thus \(L=\Sig_3(G,a)[X]\) consists of two isolated vertices. The facets are \(\mathcal{F}_1=\{v_2\}\), \(\mathcal{F}_2=\{v_5\}\), with patterns \(D_1=\{v_5\}\), \(D_2=\{v_2\}\) and sets
\(U_1=\{v_4,v_6\}\), \(U_2=\{v_1,v_3\}\).
Both weight inequalities in the covering sequence are equalities: the first contribution is \(d+a(D_1)=2\), and the second is \(1+a(D_2)=2\). Its length is \(2=\ell(X)-d+1\). Moreover \(\HH_0(L;K)\cong K\), so the bound
\(j\le\ell(X)-d-1=0\) is attained.
\end{remark}

\section{The positive-weight homological bound}\label{sec:positive}

\subsection{} For a fixed total weight \(A\) and level \(t\), write \(k=A-2t\). We call this integer the weight budget. It can be negative; its role is to measure the allowed homology degree after the graph invariant is added.

\begin{theorem}[Positive weights]\label{thm:positive}
Suppose every \(a_v\) is a positive integer and \(t\) is an integer with \(1\le t\le\alpha_a(G)\). Put \(k=|a|-2t\). If \(k<0\), then \(\Sig_t(G,a)\) is acyclic. In general,
\[
 \HH_j(\Sig_t(G,a);K)\ne0 \quad\Rightarrow\quad j\le k+\imn(G)-1.
\]
\end{theorem}
\begin{proof}
We use lexicographic induction on \((|V(G)|,\ \alpha_a(G)-t)\). Thus the assertions for every positive level and every positive weight vector on a graph with fewer vertices are available. For a fixed graph and weight vector, we first prove the top level \(t=\alpha_a(G)\) and then descend one level at a time. Levels above the maximum weight are void and have zero chain complex, so any use of an empty level is vacuous. For an edgeless graph at a nonvoid positive level, \(\Sig_t(G,a)=2^{V(G)}\) is a nonempty simplex. We may therefore assume \(\imn(G)\ge1\).

\smallskip\noindent
\emph{Step 1: the exchange inequality at the top level.} 
Put \(\alpha=\alpha_a(G)\) and
\[
 \lambda=\min\{\ell(X):X\in\Ind(G)\}\le0.
\]
For a maximum-weight independent set \(W\), an independent set \(X\), and \(D=W\cap X\), the set
\(W'=(W\setminus N(X))\cup X\) is independent. Since \(D\subseteq W\), we have \(W\cap N(D)=\emptyset\); also \(N(D)\subseteq N(X)\). Therefore
\begin{equation}\label{eq:exchange}
 \begin{split}
 a(W')-a(W)
 &=a(X)-a(D)-a(W\cap N(X))\\
 &\ge a(X)-a(D)-a(N(X)\setminus N(D))\\
 &=\ell(D)-\ell(X).
 \end{split}
\end{equation}
The left side cannot be positive because \(W\) has maximum weight. Positivity of the weights also implies that every such \(W\) is maximal independent, so
\[
 N(W)=V(G)\setminus W,\qquad
 \ell(W)=|a|-2\alpha.
\]
These observations give the following three exhaustive cases.

\smallskip\noindent
\emph{Case 1a: \(\lambda<0\).}
Choose an inclusion-minimal independent set \(X\) with \(\ell(X)=\lambda\). It is nonempty, and every proper subset has defect greater than \(\lambda\). If a maximum \(W\) did not contain \(X\), then \(D=W\cap X\subsetneq X\), and \eqref{eq:exchange} would give \(a(W')>a(W)\), a contradiction. Hence every maximum contains \(X\), and
\(\Sig_\alpha(G,a)\) is a cone with any vertex of \(X\) as apex. In particular it is acyclic. This case includes every negative top budget: if \(k=|a|-2\alpha<0\), then \(\lambda\le\ell(W)=k<0\).

\smallskip\noindent
\emph{Case 1b: \(\lambda=0\) and a nonempty independent zero-defect set exists.} 
Choose such an \(X\) inclusion-minimal and put
\[
 Y=N(X),\qquad H=G\bs N[X],\qquad h=\alpha_a(H).
\]
We have \(a(Y)=a(X)>0\), so both \(X,Y\) are nonempty. Every nonempty proper subset of \(X\) has positive defect. Equation \eqref{eq:exchange} thus excludes \(\emptyset\ne W\cap X\subsetneq X\) for a maximum \(W\).
If \(W\cap X=\emptyset\), its exchange gain is \(a(X)-a(W\cap Y)\ge0\). It must equal zero. Because all weights are positive and \(a(Y)=a(X)\), this forces \(Y\subseteq W\). The exchange also supplies a maximum containing \(X\). Maximizing over independent sets that contain \(X\), and then using \(a(Y)=a(X)\), gives
\begin{equation}\label{eq:topbudget}
 \alpha=a(X)+h,\qquad k=|a|-2\alpha=a(H)-2h.
\end{equation}

If every maximum contains \(X\), the top complex is a cone. Otherwise choose a maximum disjoint from \(X\); it contains \(Y\), so \(Y\) is independent. Define
\[
 H'=H\bs (N(Y)\cap V(H)).
\]
For that maximum \(W\), the independent set \(W\cap V(H)\) is contained in \(V(H')\) and has weight \(\alpha-a(Y)=h\). Thus \(\alpha_a(H')\ge h\); the reverse inequality follows from \(H'\subseteq H\). Consequently \(\alpha_a(H')=h\). Consequently the top-level complex is
\begin{equation}\label{eq:topdecomposition}
 \Sig_\alpha(G,a)
 =(2^X*\Sig_h(H,a))\ \cup\
  (2^Y*\Sig_h(H',a)).
\end{equation}
Indeed a maximum contains either \(X\) and a weight-\(h\) independent set in \(H\), or \(Y\) and a weight-\(h\)
independent set in \(H'\). Conversely, all these sets are independent of weight \(\alpha\). The equality \(\alpha_a(H')=\alpha_a(H)=h\) also proves \(\Sig_h(H',a)\subseteq\Sig_h(H,a)\). Since \(X,Y,V(H)\) are pairwise disjoint, the intersection of the two complexes in \eqref{eq:topdecomposition} is exactly \(\Sig_h(H',a)\). Both pieces are cones, and augmented Mayer-Vietoris gives
\begin{equation}\label{eq:topmv}
 \HH_j(\Sig_\alpha(G,a);K)
 \cong\HH_{j-1}(\Sig_h(H',a);K).
\end{equation}

If \(h=0\), positivity implies \(H=H'=\emptyset\). The complex in \eqref{eq:topdecomposition} is the union of
two nonempty disjoint simplices. Its homology is confined to degree zero, and \(k=0\), so the required bound follows from \(\imn(G)\ge1\). If \(h>0\), apply induction to \(H'\) at its nonvoid level \(h\). Its budget is
\(k'=a(H')-2h\le a(H)-2h=k\). If \(k'<0\), the intersection in \eqref{eq:topdecomposition} and then the union are acyclic. Otherwise \eqref{eq:topmv} permits homology only in degrees \(j\le k'+\imn(H')\). There is an edge between \(X\) and \(Y=N(X)\), because \(Y\) is nonempty. Its endpoints are codisjoint to \(H'\): \(H\) avoids all neighbours of \(X\), and \(H'\) avoids all neighbours of \(Y\) in \(H\). Adding this edge to any induced matching of \(H'\) gives \(\imn(H')+1\le\imn(G)\). Hence \(j\le k+\imn(G)-1\).

\smallskip\noindent
\emph{Case 1c: every nonempty independent set has positive defect.}
For a maximum \(W\), we have \(k=\ell(W)\ge1\). Apply Lemma~\ref{lem:vertexinsertion} with
\(\Delta=\{\emptyset\}\) and \(\Gamma=\Sig_\alpha(G,a)\).
Every nonempty face \(X\) of \(\Gamma\) satisfies \(f(X)=\alpha\). Write \(H=G\bs N[X]\) and \(h=\alpha_a(H)\).
Equation \eqref{eq:weightedlink} identifies its insertion link as 
\[
 \sd(\lk_{\Sig_\alpha(G,a)}X)=\sd\Sig_h(H,a).
\]
Here the lower factor in \eqref{eq:insertionlink} is the unit complex. The budget of the displayed residual level is
\[
 a(H)-2h=k-\ell(X)\le k-1.
\]
If \(H\ne\emptyset\), positivity gives \(h>0\), and induction applies. The link is acyclic when its budget is negative; otherwise its homology degrees are at most
\[
 k-\ell(X)+\imn(H)-1\le k+\imn(G)-2.
\]
If \(H=\emptyset\), the link is the unit, whose only homology degree is \(-1\), also within this bound.
The initial unit has no homology above \(-1\). Lemma~\ref{lem:vertexinsertion}, with \(b=k+\imn(G)-1\), proves the top-level assertion in this case. The three cases complete the top level.

\smallskip\noindent
\emph{Step 2: descent from level \(t+1\) to level \(t\).} 
Let \(1\le t<\alpha\), assume the assertions at \(t+1\), and put \(k=|a|-2t\). Use Lemma~\ref{lem:vertexinsertion} with \(\Delta=\Sig_{t+1}(G,a)\) and \(\Gamma=\Sig_t(G,a)\).
The new nonempty faces are exactly the \(X\) with \(f(X)=t\), because \(f(X)\) is integer-valued.
For each such \(X\), write \(H=G\bs N[X]\) and \(h=\alpha_a(H)\). The equality \(f(X)=a(X)+h=t\) and
\eqref{eq:weightedlink} give \(\lk_{\Sig_t(G,a)}X=\Sig_h(H,a)\). Thus its insertion link is
\begin{equation}\label{eq:descendinglink}
 \sd\bigl(\Sig_{t+1}(G,a)[X]\bigr)
 *\sd\bigl(\Sig_h(H,a)\bigr).
\end{equation}
This identity accounts for all old proper subfaces and all already inserted strict superfaces; their chains are precisely the two factors and their joins.

Apply Lemma~\ref{lem:patterns} with threshold \(t+1\). Since \((t+1)-f(X)=1\), its first factor before subdivision is either a cone, or satisfies
\[
 \ell(X)\ge1,\qquad
 \HH_r(\Sig_{t+1}(G,a)[X];K)\ne0
 \ \Rightarrow\ r\le\ell(X)-2.
\]
The upper factor has budget
\begin{equation}\label{eq:residualbudget}
 k_H=a(H)-2h=k-\ell(X).
\end{equation}

First suppose \(k<0\). If the lower factor is a cone, the join in \eqref{eq:descendinglink} is acyclic by \eqref{eq:join}. In the other alternative, \(k_H<0\). The residual graph cannot be empty, because an empty residual has \(h=0\) and budget zero. Hence \(h>0\), induction applies to \(H\), and the upper factor is acyclic. Every insertion link is therefore acyclic. The initial complex \(\Sig_{t+1}(G,a)\) has budget \(k-2<0\)
and is acyclic by the level induction. Lemma~\ref{lem:vertexinsertion} proves acyclicity at level \(t\).

Now suppose \(k\ge0\). Conical lower factors again give acyclic insertion links. For a nonconical lower factor, an upper factor with negative budget is acyclic by induction. If \(H\ne\emptyset\) and both factors have nonzero homology, induction and \eqref{eq:join} bound the link degree by
\[
 (\ell(X)-2)+(k-\ell(X)+\imn(H)-1)+1
 \le k+\imn(G)-2.
\]
If \(H=\emptyset\), the upper factor is the unit and \eqref{eq:residualbudget} gives \(k=\ell(X)\).
The link then has no homology above \(k-2\), which also satisfies the required bound. Finally, the initial complex has budget \(k-2\), so it is acyclic when this budget is negative and otherwise has homology only through \(k+\imn(G)-3\). Lemma~\ref{lem:vertexinsertion} proves the bound \(k+\imn(G)-1\) after all insertions.
This completes both inductions.
\end{proof}

\begin{remark}[Equality with positive weights]\label{rem:positivesharp}
For the cycle \(C_5\), give every vertex weight one and take \(t=2=\alpha_a(C_5)\). Every independent set extends to one of size two, so \(\Sig_2(C_5,a)=\Ind(C_5)\). This independence complex is itself a cycle on five vertices, and \(\HH_1(\Sig_2(C_5,a);K)\cong K\). Here \(|a|=5\), \(k=1\), and \(\imn(C_5)=1\); hence
\(1=k+\imn(C_5)-1\), giving equality with positive budget. More generally, for the disjoint union of \(m\ge1\) copies of \(C_5\), with all weights one and \(t=2m\), the complex is the join of \(m\) such cycles. Its homology in degree \(2m-1\) is nonzero, and the bound is \((5m-4m)+m-1=2m-1\).
\end{remark}

\section{Zero weights and the mixed invariant}\label{sec:mixed}

\subsection{} Put \(P=\{v:a_v>0\}\) and \(Z=V(G)\setminus P\), the positive and zero supports of \(a\). Define
\begin{equation}\label{eq:mixdef}
 \mix(G,a):= \max\{|\mathcal{M}|+\rh(G[Z\setminus N(V(\mathcal{M}))]):\mathcal{M}\ne\emptyset,
             \mathcal{M}\text{ induced matching in }G[P]\},
\end{equation}
with value zero if there is no such matching. This invariant combines an induced matching on the positive
support with the quotient regularity of the zero-weight vertices codisjoint to its endpoints.
The family is empty exactly when \(P\) is independent; otherwise \(\mix(G,a)\ge1\).

\begin{lemma}\label{lem:mixbounds}
For an induced subgraph \(H\subseteq G\), \(\mix(H,a|_{V(H)})\le\mix(G,a)\). Moreover,
\[
 \mix(G,a)\le\rh(G)\quad\text{ and }\quad \mix(G,a)\le1+\sg(G)\ \text{when }E(G)\ne\emptyset.
\]
\end{lemma}
\begin{proof}
An induced matching on the positive support in \(H\) remains induced in \(G[P]\). The zero-weight vertices of \(H\) codisjoint to its endpoints induce a subgraph of the corresponding residual graph in \(G\). Induced monotonicity of \(\rh\) therefore compares each term in the maximum for \(H\) with a term for \(G\). If the family for \(H\) is empty, its value is zero and the inequality is immediate. This proves monotonicity.

For a matching \(\mathcal{M}\) in \eqref{eq:mixdef}, its endpoints together with \(Z\setminus N(V(\mathcal{M}))\) induce the disjoint union of \(|\mathcal{M}|\) edges and the zero-weight residual graph. Additivity and induced monotonicity of \(\rh\) show that the corresponding term is at most \(\rh(G)\). For the second bound choose an edge \(e=uv\in \mathcal{M}\). The other \(|\mathcal{M}|-1\) edges and the same residual graph lie in \(G\bs N[\{u,v\}]\), where they still induce that disjoint union. Hence
\[
 \sg(G)\ge
 |\mathcal{M}|-1+\rh(G[Z\setminus N(V(\mathcal{M}))]).
\]
Taking maxima proves the two bounds; the empty-family case follows from nonnegativity of \(\rh\) and \(\sg\).
\end{proof}

\begin{theorem}[Mixed homological bound]\label{thm:mixed}
Let \(a\in\NN^{V(G)}\), \(A=|a|\), and let \(t\) be an integer with \(1\le t\le\alpha_a(G)\).
If \(A<2t\) or \(P\) is independent, then \(\Sig_t(G,a)\) is acyclic. In general,
\begin{equation}\label{eq:mixedbound}
 \HH_j(\Sig_t(G,a);K)\ne0
 \quad\Rightarrow\quad
 j\le A-2t+\mix(G,a)-1.
\end{equation}
\end{theorem}
\begin{proof}
We induct on the total number of vertices, allowing zero weights. We also use the assertions at positive levels
\(t>\alpha_a(H)\) on induced subgraphs: those complexes are void, so their chain complexes are zero and every assertion about their homology is vacuous.

Suppose first that a vertex \(z\in Z\) is adjacent to a positive vertex. Put \(r=a(N(z))\ge1\).
Deletion and the candidate link are
\begin{equation}\label{eq:zerodeletionlink}
 \Gamma_{\mathrm{del}}=\Sig_t(G-z,a),\qquad
 L=\Sig_t(G\bs N[z],a).
\end{equation}
Removing \(z\) from an independent set preserves its weight. Conversely, an independent set in \(G\bs N[z]\) can be joined to \(z\), also without changing its weight. Thus
\[
 \Sig_t(G,a)-z=\Gamma_{\mathrm{del}},\qquad
 z\in\Sig_t(G,a)\ \Leftrightarrow\ L\ne\void,
\]
and, when \(L\ne\void\), \(\lk_{\Sig_t(G,a)}z=L\). The deletion \(\Gamma_{\mathrm{del}}\) is nonvoid, since removal of a zero-weight vertex from a qualifying independent set preserves the weight threshold. If \(L\) is void, the whole complex is \(\Gamma_{\mathrm{del}}\); otherwise \(\Sig_t(G,a)=\Gamma_{\mathrm{del}}\cup(z*L)\) with \(L\subseteq\Gamma_{\mathrm{del}}\).

The total weights of the two induced graphs in \eqref{eq:zerodeletionlink} are \(A\) and \(A-r\), respectively.
If \(A<2t\), induction makes the deletion and every nonvoid link acyclic, since both total weights are less than \(2t\). If \(P\) is independent, their positive supports are also independent, and the same conclusion holds.
When the link is void there is nothing to attach; otherwise Lemma~\ref{lem:attach} proves acyclicity of the union.

We can therefore assume \(k=A-2t\ge0\) and \(P\) is not independent, so \(\mix(G,a)\ge1\). Apply Lemma~\ref{lem:mixbounds} specifically to \(G-z\) and \(G\bs N[z]\):
\[
 \mix(G-z,a)\le\mix(G,a),\qquad
 \mix(G-N[z],a)\le\mix(G,a).
\]
Induction and these inequalities bound the deletion degree by \(k+\mix(G,a)-1\) and every nonzero link degree by
\[
 k-r+\mix(G\bs N[z],a)-1
 \le k+\mix(G,a)-2.
\]
This reasoning also covers a residual negative budget, when induction makes the link acyclic. If the link is void we keep the deletion bound; otherwise Lemma~\ref{lem:attach} proves \eqref{eq:mixedbound}.

It remains to consider the case in which no zero-weight vertex is adjacent to a positive-weight vertex.
There are then no edges between \(P\) and \(Z\), and the definition of the weighted complex gives
\begin{equation}\label{eq:mixedjoin}
 \Sig_t(G,a)=\Sig_t(G[P],a)*\Ind(G[Z]).
\end{equation}
The positive factor is nonvoid, and \(P\ne\emptyset\), because \(t\ge1\). If \(P\) is independent, this factor is the nonempty simplex \(2^P\). If \(A<2t\), it is acyclic by Theorem~\ref{thm:positive}. In either case \eqref{eq:join} makes the whole join acyclic. In the remaining case \(G[P]\) has an edge and \(A\ge2t\).
Every matching in \eqref{eq:mixdef} has all of \(Z\) as its zero-weight residual, so
\[
 \mix(G,a)=\imn(G[P])+\rh(G[Z]).
\]
Theorem~\ref{thm:positive} bounds the homology degree of the first factor by \(A-2t+\imn(G[P])-1\).
Equation \eqref{eq:hochster} bounds that of the second by \(\rh(G[Z])-1\). The join formula \eqref{eq:join} therefore permits homology only in degrees
\[
 j\le
 (A-2t+\imn(G[P])-1)+(\rh(G[Z])-1)+1,
\]
which is \eqref{eq:mixedbound}. This includes \(Z=\emptyset\): the second factor is then the unit complex, with homology in degree \(-1\).
\end{proof}

\begin{remark}[Why zero weights remain in the argument]\label{rem:zeroweights}
On \(K_2\sqcup C_5\), give the endpoints of \(K_2\) weight one and give \(C_5\) weight zero, with \(t=1\).
The complex is \(S^0*\Ind(C_5)\), with nonzero homology in degree two. Here \(A=2\) and \(\imn(G)=2\), so
\(A-2t+\imn(G)-1=1\). Thus the positive-weight bound does not extend by simply allowing zeros. Since \(\rh(C_5)=2\), the mixed invariant is \(\mix(G,a)=1+2=3\), and the bound in \eqref{eq:mixedbound} is the attained value two.
\end{remark}

\section{Symbolic regularity formula}\label{sec:symbolic}

\begin{theorem}\label{thm:symbolic}
For every simple graph \(G\) with at least one edge, every field \(K\), and every \(q\geq 1\),
\[
 \reg S_q(G)=\max\{q+\rh(G),\,2q+\sg(G)\}.
\]
\end{theorem}
\begin{proof}
The lower bound is Proposition~\ref{prop:commonlower}. For the upper bound, consider a multidegree \(\gamma\), put \(\eta=\{v:\gamma_v<0\}\), and suppose \(H^i_{\m}(S_G/S_q)_\gamma\ne0\). If \(\eta\) contains an edge, its localization inverts a power of an edge, which is impossible. Thus \(\eta\) is independent. Set
\[
 H=G\bs N[\eta],\quad r=\gamma(N(\eta)),\quad
 b=\gamma|_{V(H)},\quad M=|b|,\quad p=q-r.
\]
Both \(r\) and \(b\) are nonnegative. The minimal covers of \(G\) disjoint from \(\eta\) are exactly
\begin{equation}\label{eq:coverbijection}
 N(\eta)\sqcup C_H,\quad\text{ with } C_H\text{ a minimal cover of }H.
\end{equation}
Every neighbour of \(\eta\) is necessary because of an edge to \(\eta\); the remaining cover is minimal precisely when it is minimal in \(H\). This proves the bijection. If \(p\le0\), every surviving cover has weight at least \(q\), so the degree complex is void. Therefore \(p>0\).

No neighbour of \(\eta\) can be a vertex of the degree complex: inverting it together with \(\eta\) inverts an edge. A face in \(V(H)\) belongs to the degree complex exactly when it extends to an independent set whose complement cover has \(b\)-weight at most \(p-1\). This is the usual symbolic-power degree-complex description; see Minh-Trung \cite[Sec. 1]{MT}. We record the cover argument above also to fix its convention for negative coordinates. Consequently
\begin{equation}\label{eq:symbolicdegree}
 \Delta_\gamma(S_q)=\Sig_{M-p+1}(H,b).
\end{equation}
Let \(j=i-|\eta|-1\). The ideal regularity contribution satisfies
\begin{equation}\label{eq:signedshift}
 |\gamma|+i+1
 =\gamma(\eta)+|\eta|+r+M+j+2
 \le r+M+j+2.
\end{equation}
This uses \(\gamma(\eta)+|\eta|\le0\), covering all negative coordinates, not only those equal to \(-1\). Put \(t=M-p+1\).

If \(t\le0\), the complex in \eqref{eq:symbolicdegree} is \(\Ind(H)\), \(M\le p-1\), and \(j+1\le\rh(H)\). Thus
\[
 r+M+j+2\le r+p+\rh(H)\le q+\rh(G).
\]
This includes \(H=\emptyset\), with the unit complex, \(j=-1\), and \(\rh(H)=0\). If \(t\ge1\), a nonzero homology contribution requires that \(H\) have an edge: otherwise a nonvoid level is a nonempty simplex. Theorem~\ref{thm:mixed} and Lemma~\ref{lem:mixbounds} give \(j\le M-2t+\sg(H)\). Therefore
\[
 |\gamma|+i+1
 \le r+2M-2t+\sg(H)+2
 =2q-r+\sg(H)\le2q+\sg(G).
\]
Taking the maximum over all multidegrees and indices proves the asserted upper bound.
\end{proof}

\section{Localized orders and socle bounds}\label{sec:socles}

Throughout Sections~\ref{sec:socles}-\ref{sec:upper}, the letter \(L\) denotes one of the discrepancy families \(Q,R,N\). Thus \(L_q=J_+/J_-\), where \((J_+,J_-)\) is respectively \((S_q,A_q)\), \((S_q,B_q)\), or \((B_q,A_q)\). For a nonnegative integer vector \(a\) and a set \(X\subseteq V(G)\), define the \emph{localized orders} by
\[
 \omega_{a,X}(G):=\lim_{n\longrightarrow\infty}
       \omega_{a+n\mathbf1_X}(G),
 \qquad \omega\in\{\nu,\nu^*,\tau\}.
\]
The limits are taken in \([0,\infty]\). They are monotone limits; for independent \(X\), the proof below gives their finite values and shows that these values are attained for all sufficiently large \(n\). An exponent on a variable in \(X\) therefore has no effect on the localized orders.

A set \(X\) is \emph{active in degree \(a\) for \(L_q\)} if \((L_q(G)[x_v^{-1}:v\in X])_a\ne0\). A \emph{maximal active face} means an active set maximal under inclusion among active sets in this fixed degree. Every active set is independent. When \(x^a\) represents a nonzero class in \(L_q(G)\), the empty set is active.

\begin{lemma}[Localization and the residual class]\label{lem:local}
Let \(a\in\NN^{V(G)}\), let \(X\) be independent, and put
\[
 r=a(N_G(X)),\qquad H=G\bs N_G[X],\qquad
 c=a|_{V(H)},\qquad p=q-r.
\]
Then
\begin{equation}\label{eq:localizedorders}
 \nu_{a,X}(G)=r+\nu_c(H),\qquad
 \nu^*_{a,X}(G)=r+\nu_c^*(H),\qquad
 \tau_{a,X}(G)=r+\tau_c(H).
\end{equation}
For an arbitrary set \(X\) containing an edge, the localizations of \(A_q,B_q,S_q\) at \(X\) are the unit ideal. If \(X\) is active for a discrepancy, then \(p>0\) and \(H\) has at least one edge.

For independent \(X\) and \(p>0\), there is a canonical \(K\)-linear isomorphism
\begin{equation}\label{eq:residualclass}
 \Phi_{X,a}:
 \bigl(L_q(G)[x_v^{-1}:v\in X]\bigr)_a
       \xrightarrow{\ \cong\ } (L_p(H))_c,
 \qquad [x^a]\longmapsto[x^c],
\end{equation}
with the convention that the map between two zero spaces is the unique map. These maps are compatible with further localization in variables of \(H\). If \(X\) is a maximal active face, the image of \([x^a]\) under \(\Phi_{X,a}\) is a nonzero element of \(H^0_{\m_H}(L_p(H))_c\).
\end{lemma}
\begin{proof}
After inverting \(X\), every unit of capacity in \(N_G(X)\) can be matched to a neighbour in \(X\). These edges, together with an optimal matching in \(H\), give the lower bounds in the first two identities. Every edge not wholly in \(H\) uses capacity in \(N_G(X)\): the set \(X\) is independent and has no neighbour in \(H\). The total weight of such edges is therefore at most \(r\). The remaining edges have total weight at most the corresponding optimum in \(H\). This proves both matching identities. The construction uses only finitely much capacity in \(X\), so it also justifies the assertion about sufficiently large \(n\).

A cover avoiding \(X\) contains \(N_G(X)\); its remaining vertices cover \(H\). Conversely, \(N_G(X)\) together with a cover of \(H\) is a cover of \(G\) avoiding \(X\). Taking the minimum proves the third identity. A cover meeting \(X\) has arbitrarily large weight when the capacities on \(X\) tend to infinity and cannot improve
this finite minimum.

Inverting an edge makes its \(q\)th power a unit. For independent \(X\), if \(r\ge q\), the localized ordinary ideal already contains \(x^a\), so every discrepancy component is zero. If \(r<q\) and \(H\) is edgeless, all residual orders are zero and even the localized symbolic ideal does not contain \(x^a\). This proves the activity assertions.

Every multigraded component of a monomial quotient is either zero or one-dimensional. Applying \eqref{eq:orders} to \eqref{eq:localizedorders} shows that the two components in \eqref{eq:residualclass} are simultaneously zero or simultaneously spanned by the displayed nonzero monomial classes. This defines the asserted isomorphism; it does not identify the two ambient polynomial rings.

More explicitly, fix the coordinates outside \(H\). The direct sum of the localized components with these fixed coordinates is an \(S_H\)-module, and division of their monomial symbols by the fixed factor outside \(H\) identifies this module with \(L_p(H)\). The same statement remains valid after localizing in any variables
of \(H\). Thus the component maps commute with further localization: a surviving monomial class maps to the corresponding monomial class, and a class killed by localization maps to zero.

Finally, maximality of an active \(X\) says that its residual class becomes zero after localizing in each individual variable of \(H\). Hence for every \(v\in V(H)\), some power \(x_v^{n_v}\) annihilates that class. A sufficiently high power of \(\m_H\), for example any power of degree greater than \(\sum_v(n_v-1)\), annihilates it as well. This is precisely membership in \(H^0_{\m_H}(L_p(H))\).
\end{proof}

For \(a\in\NN^{V(G)}\), activity is equivalently membership in \(\Delta_a(J_-)\setminus\Delta_a(J_+)\). Let
\(\mathcal{C}(G,q,a;L)\) be the chain complex with one basis vector for each active set \(U\) in index \(|U|\), and boundary given by signed deletion of a vertex, with inactive faces discarded. This is the augmented relative chain complex of \((\Delta_a(J_-),\Delta_a(J_+))\), shifted by one. Dualizing the finite-dimensional degree component of the \v{C}ech complex gives 
\begin{equation}\label{eq:relativecech}
 H_i\bigl(\mathcal{C}(G,q,a;L)\bigr)
       \cong H^i_{\m}(L_q(G))_a^\vee,
 \qquad a\in\NN^{V(G)}.
\end{equation}
The active empty face, when present, is in index zero. The identification is the nonnegative-degree chain form of the relative Hochster-Takayama formula \cite[Thm. 3.2]{HM}. We give the corresponding statement for negative coordinates at the end of this section.

Recall that \(N_H(U)=\bigcup_{u\in U}N_H(u)\). In particular, \(N_H(U)\) may intersect \(U\) when \(U\) is not independent. This convention is necessary in the minimum-cut argument below.

\begin{lemma}[Fractional matching defect]\label{lem:fractionaldefect}
For every nonnegative capacity vector \(b\),
\begin{equation}\label{eq:fractionaldefect}
 2\nu_b^*(H)
 =|b|+\min_{X\in\Ind(H)}
          \bigl(b(N_H(X))-b(X)\bigr).
\end{equation}
\end{lemma}
\begin{proof}
This is the capacitated fractional matching defect formula; see \cite{Schrijver}. For the precise neighbourhood
convention, take left and right copies of \(V(H)\), each with capacities \(b_v\), and put both bipartite copies of each edge of \(H\). A fractional matching \(y\) gives a feasible bipartite flow of value \(2\sum_e y_e\), by using \(y_{uv}\) on both copies of \(uv\). Conversely, from a bipartite flow \(f\), put
\[
 y_{uv}=\frac{f_{u_Lv_R}+f_{v_Lu_R}}2.
\]
Its incidence at \(v\) is half the sum of the outgoing and incoming flows at the two copies of \(v\), hence at most \(b_v\). Its total weight is half the flow value. The maximum bipartite flow therefore equals \(2\nu_b^*(H)\).

The minimum-cut formula gives
\[
 2\nu_b^*(H)
 =\min_{U\subseteq V(H)}
       \bigl(b(V(H)\setminus U)+b(N_H(U))\bigr)
 =|b|+\min_U\bigl(b(N_H(U))-b(U)\bigr).
\]
For arbitrary \(U\), set \(X=U\setminus N_H(U)\). The set \(X\) is independent and
\(N_H(X)\subseteq N_H(U)\setminus U\). Consequently
\[
 b(N_H(X))-b(X)
 \le b(N_H(U)\setminus U)-b(U\setminus N_H(U))
 =b(N_H(U))-b(U).
\]
Thus restricting the minimum to independent sets does not change it, proving \eqref{eq:fractionaldefect}.
\end{proof}

Chau, H\`a and Vu \cite[Lemmas 3.2, 3.3]{CHV} prove the following socle criterion: if \((F_p(H):x^b)=\m_H\), then \(|b|=2p-1\), and the corresponding independent-set defects are strictly positive for nonempty independent sets. We reconstruct the implication needed here and then obtain a short induced odd cycle. 

\begin{lemma}[Fractional socle and an odd cycle]\label{lem:fracsocle}
If \(H^0_{\m_H}(B_p(H))_c\ne0\), then
\(
 |c|\le2p-1,
\)
and \(H\) contains an induced odd cycle of length at most \(2p-1\).
\end{lemma}
\begin{proof}
The degree \(c\) is nonnegative and the class is represented by a monomial. Its cyclic submodule is finite-dimensional because the class is annihilated by a power of \(\m_H\). A nonzero monomial multiple of maximum total degree is therefore a socle class \([x^b]\), with \(b\ge c\). Numerator membership persists under
multiplication, so
\[
 \nu_b^*(H)<p\le\tau_b(H),\qquad
 \nu_{b+e_v}^*(H)\ge p\quad(v\in V(H)).
\]
Write \(\ell_b(X)=b(N_H(X))-b(X)\). If a nonempty independent \(X\) attained the minimum in \eqref{eq:fractionaldefect}, then increasing the capacity at any \(v\in X\) would leave \(|b|+\ell_b(X)\) unchanged, since \(X\cap N_H(X)=\emptyset\). The same formula would give
\[
 2\nu_{b+e_v}^*(H)\le |b|+\ell_b(X)<2p,
\]
a contradiction. Hence the empty set is the unique minimizer, the minimum is zero, and \(2\nu_b^*(H)=|b|<2p\). On the other hand, the total-capacity bound and \(\nu_{b+e_v}^*(H)\ge p\) give \(2p\le |b|+1\). Since
\(|b|\) is integral, \(|b|=2p-1\).

The graph induced on the positive support of \(b\) is not bipartite. Otherwise capacitated bipartite matching and cover duality, together with deletion of zero-capacity vertices for the three orders, would give
\(\nu_b(H)=\nu_b^*(H)=\tau_b(H)\), contrary to the displayed inequalities. A shortest odd cycle in the positive support has no chord, hence is induced in \(H\), and has at most \(|b|=2p-1\) vertices.
\end{proof}

We use the Gallai-Edmonds structure theorem \cite[Thm. 3.2.1]{LP}. For a finite graph \(\mathcal{H}\), let
\(D_{\mathrm{GE}}\) consist of the vertices exposed by some maximum matching, and put
\[
 A_{\mathrm{GE}}=N_{\mathcal{H}}(D_{\mathrm{GE}})
                   \setminus D_{\mathrm{GE}},\qquad
 C_{\mathrm{GE}}=V(\mathcal{H})
                   \setminus(D_{\mathrm{GE}}\cup A_{\mathrm{GE}}).
\]
The components of \(\mathcal{H}[D_{\mathrm{GE}}]\) are factor-critical. Every maximum matching is perfect on
\(C_{\mathrm{GE}}\), is almost perfect within each such component, and matches each vertex of \(A_{\mathrm{GE}}\) to a distinct component of \(D_{\mathrm{GE}}\). If there are \(l\) such components, then
\[
 |V(\mathcal{H})|-2\nu(\mathcal{H})
        =l-|A_{\mathrm{GE}}|.
\]

\begin{lemma}[Ordinary socle and codisjoint odd cycles]\label{lem:ordinarysocle}
Let \(L=Q\) or \(L=N\). If \(H^0_{\m_H}(L_p(H))_c\ne0\), there are integers \(l\ge1\), \(s\ge0\), a nonzero monomial socle multiple \([x^b]\) with \(b\ge c\), and pairwise vertex-disjoint codisjoint induced odd cycles \(C_1,\ldots,C_l\) in \(H\), such that
\begin{align}
 |b|&=2p-2+l-s,\label{eq:soclemass}\\
 l+s&\le p-1,\label{eq:soclels}\\
 \sum_{j=1}^l\frac{|V(C_j)|-1}{2}
      &\le p-1-s.\label{eq:soclecycles}
\end{align}
For \(L=N\), one also has \(l-s\ge2\), and every pair of these cycles has total length at most \(2p\).
\end{lemma}
\begin{proof}
As in the preceding proof, choose a nonzero monomial socle multiple \([x^b]\), with \(b\ge c\). Since numerator membership persists,
\[
 x^b\notin I(H)^p,\qquad
 x_vx^b\in I(H)^p\quad(v\in V(H)).
\]
In particular \(H\) has no isolated vertex: multiplication by a variable corresponding to an isolated vertex cannot change membership in \(I(H)^p\).

Form the clone graph \(\mathcal{H}_b\) by replacing \(v\) with \(b_v\) independent clones and replacing each edge with all edges between its two clone classes. A type with \(b_v=0\) contributes no old clone. The matching number of this graph is \(\nu_b(H)\). Adding one clone increases a matching number by at most one, so the socle conditions give
\[
 \nu(\mathcal{H}_b)=p-1,\qquad
 \nu(\mathcal{H}_{b+e_v})=p
           \quad(v\in V(H)).
\]
In a matching of size \(p\) in the latter graph, the new clone must be used. Deleting its incident edge leaves a maximum matching of \(\mathcal{H}_b\) exposing the other endpoint. Consequently every original type, including a type with \(b_v=0\), has a neighbour in \(D_{\mathrm{GE}}\) of \(\mathcal{H}_b\). Every old clone of that type has the same neighbour. It follows that \(C_{\mathrm{GE}}=\emptyset\) and that each vertex of \(D_{\mathrm{GE}}\) has a neighbour in \(D_{\mathrm{GE}}\). No component of \(\mathcal{H}_b[D_{\mathrm{GE}}]\) is therefore a singleton.

Let these components be \(\mathcal{D}_1,\ldots,\mathcal{D}_l\), and set \(s=|A_{\mathrm{GE}}|\). The structure theorem yields
\[
 |b|=2p-2+l-s,\qquad
 p-1=s+\sum_{j=1}^l\frac{|V(\mathcal{D}_j)|-1}{2}.
\]
Each nontrivial factor-critical component has at least three vertices, giving \eqref{eq:soclels}. Also
\(|b|+1\ge2p\), since a graph obtained by adding one clone has a \(p\)-matching. Hence \(l-s\ge1\), in particular \(l\ge1\).

Let \(P_j\) be the set of original types occurring in \(\mathcal{D}_j\). These sets are disjoint. Indeed, two clones of the same type in different components would share a neighbour in \(D_{\mathrm{GE}}\), as proved above, and this neighbour would connect the components. The sets are also codisjoint: an edge between two original types gives an edge between every pair of clones of these types. Each \(H[P_j]\) is nonbipartite, because
otherwise \(\mathcal{D}_j\) would be a bipartite factor-critical graph with at least three vertices, which is impossible. Choose a shortest odd cycle \(C_j\) in \(H[P_j]\). It is induced in \(H\) and satisfies
\[
 |V(C_j)|\le |P_j|\le |V(\mathcal{D}_j)|.
\]
Summing proves \eqref{eq:soclecycles}.

For \(L=N\), the socle multiple still belongs to \(B_p(H)\), so \(|b|\ge2p\). Formula~\eqref{eq:soclemass} gives \(l-s\ge2\). For any two components, renumbered as the first two,
\begin{align*}
 \frac{|V(C_1)|+|V(C_2)|}{2}
 &\le 1+\frac{|V(\mathcal{D}_1)|-1}{2}
          +\frac{|V(\mathcal{D}_2)|-1}{2}\\
 &=p-s-\sum_{j=3}^l\frac{|V(\mathcal{D}_j)|-1}{2}
 \le p.
\end{align*}
This proves the pair bound. The cycles belong to \(H\); they need not belong to the positive support of the initial degree \(c\), since taking the socle multiple can enlarge that support.
\end{proof}

\begin{lemma}[Existence and monotonicity of cycle invariants]\label{lem:profileexist}
If \(Q_q(G)\ne0\) or \(R_q(G)\ne0\), then \(\mathcal{C}_q(G)\ne\emptyset\). If \(N_q(G)\ne0\), then
\(\mathcal{P}_q(G)\ne\emptyset\). For an induced subgraph \(H\subseteq G\) and \(1\le p\le q\),
\[
 \alpha_{K,p}(H)\le\aq(G),\qquad
 \beta_{K,p}(H)\le\bq(G).
\]
Whenever the corresponding invariants are finite,
\[
 \aq(G)\le\sg(G),\qquad
 \bq(G)\le\aq(G)-1.
\]
\end{lemma}
\begin{proof}
Choose a nonzero monomial class of degree \(a\in\NN^{V(G)}\). Its empty face is active, so a maximal active face exists. Lemma~\ref{lem:local} produces a nonzero torsion class on an induced residual graph \(H\), at a level
\(1\le p\le q\). For \(B\), Lemma~\ref{lem:fracsocle} gives an induced odd cycle of length at most \(2p-1\). For
\(Q\), Lemma~\ref{lem:ordinarysocle} gives a cycle with \((|V(C)|-1)/2\le p-1\), so again \(|V(C)|\le2p-1\).
For \(N\), it gives a codisjoint pair of total length at most \(2p\). These cycles remain induced, vertex-disjoint, and codisjoint as applicable in \(G\).

A cycle or pair admissible in \((H,p)\) is admissible in \((G,q)\). Its coneighbourhood in \(H\) is an induced
subgraph of its coneighbourhood in \(G\), proving monotonicity by \eqref{eq:hochster}. The coneighbourhood of an edge of a cycle contains the coneighbourhood of the cycle, giving \(\aq(G)\le\sg(G)\). For a pair \(C_1,C_2\) attaining \(\bq(G)\), each cycle is admissible for \(\mathcal{C}_q(G)\). The coneighbourhood of \(C_1\) contains the induced disjoint union of \(C_2\) and the common coneighbourhood. Additivity of \(\rh\) on disjoint unions and \(\rh(C_2)\ge1\) yield \(\aq(G)\ge1+\bq(G)\).
\end{proof}

\begin{lemma}[Negative multidegrees in the \v{C}ech complex]\label{lem:negativecech}
Let \(\gamma\in\mathbb Z^{V(G)}\), and put \(\eta=\{v:\gamma_v<0\}\). If \(\eta\) is not independent, then \(H^i_{\m}(L_q(G))_\gamma=0\) for every \(i\). If \(\eta\) is independent, set 
\[
 H=G\bs N_G[\eta],\qquad r=\gamma(N_G(\eta)),\qquad c=\gamma|_{V(H)},\qquad p=q-r.
\]
Here \(r\ge0\) and \(c\ge0\). If \(r\ge q\), all the same cohomology components vanish. If \(r<q\), there are natural isomorphisms 
\begin{equation}\label{eq:negativecech}
 H^i_{\m}(L_q(G))_\gamma \cong H^{i-|\eta|}_{\m_H}(L_{q-r}(H))_c.
\end{equation}
The right-hand side is zero when \(i-|\eta|<0\).
\end{lemma}
\begin{proof}
Consider the degree-\(\gamma\) part of the \v{C}ech complex on all variables of \(S_G\). Its summand indexed by
\(U\subseteq V(G)\) is \((L_q(G)[x_v^{-1}:v\in U])_\gamma\), in cohomological index \(|U|\). Since \(L_q(G)\) has only nonnegative multidegrees, this summand is zero unless \(\eta\subseteq U\). If \(\eta\) contains an edge, every such localization is zero.

Suppose that \(\eta\) is independent. Any summand also inverting a vertex of \(N_G(\eta)\) is zero, because it inverts an edge with an endpoint in \(\eta\). Thus every possibly nonzero summand has the form 
\[
 U=\eta\sqcup Y,\qquad Y\subseteq V(H).
\]
In particular there are no surviving \v{C}ech factors contributed by variables in \(N_G(\eta)\). Their nonnegative exponents enter only through the fixed number \(r\).

Inverting \(\eta\) makes its exponents irrelevant. Applying Lemma~\ref{lem:local}, and then localizing in \(Y\), gives the component identification 
\[
 \bigl(L_q(G)[x_v^{-1}:v\in\eta\cup Y]\bigr)_\gamma
 \cong \bigl(L_{q-r}(H)[x_v^{-1}:v\in Y]\bigr)_c
\]
when \(q-r>0\); if \(Y\) contains an edge, both sides are zero. If \(r\ge q\), the ordinary denominator already contains the monomial after localizing in \(\eta\), so every summand is zero.

For \(r<q\), the displayed component maps commute with the localization maps in the \v{C}ech differential. Ordering the vertices of \(\eta\) first, and using the usual orientation sign for a degree shift, identifies the entire degree-\(\gamma\) complex with the degree-\(c\) \v{C}ech complex of \(L_{q-r}(H)\), shifted upward by \(|\eta|\). Equivalently, if the residual summand is in index \(j\), multiplying its monomial identification
by \((-1)^{|\eta|j}\) removes the constant sign contributed by the vertices of \(\eta\). Taking cohomology proves \eqref{eq:negativecech}.
\end{proof}

\section{Sufficient sets, minimal blocks and their collisions}\label{sec:blocks}

Fix \(a\in\NN^{V(G)}\). For an independent set \(X\), write
\[
 \ell_a(X)=a(N_G(X))-a(X).
\]
A vertex \(v\) is \emph{good} if \(\ell_a(\{v\})\le0\). A \emph{minimal block} is a nonempty independent set \(D\) which is inclusion-minimal subject to \(\ell_a(D)\le0\). An independent set \(J\) is \emph{sufficient} if there is an integral capacitated matching in the bipartite graph with parts \(N_G(J)\) and \(J\), using their edges in \(G\), which saturates all capacity on the \(N_G(J)\) side and uses at most \(a_v\) incidences at every vertex on the \(J\) side. Thus each edge may have a nonnegative integral multiplicity, and the capacity is \(a\) on both sides. For \(Y\subseteq J\), put 
\[
 P_J(Y)=N_G(Y)\setminus N_G(J\setminus Y).
\]
This is the part of the demand which can be absorbed only in \(Y\).

We reserve \emph{codisjoint} for disjoint sets with no edge between them. Minimal blocks need not be disjoint. For arbitrary sets, the phrase \emph{no edge joins \(U\) to \(W\)} means that no edge has one endpoint in \(U\) and the other in \(W\), whether or not the two sets intersect.

\begin{lemma}[Private Hall inequalities and persistence]\label{lem:hall}
An independent set \(J\) is sufficient if and only if 
\[
 a(Y)\ge a(P_J(Y))\qquad(Y\subseteq J).
\]
For a sufficient set, put \(r=a(N_G(J))\), \(H=G\bs N_G[J]\), and \(c=a|_{V(H)}\). Then
\[
 \nu_a(G)=r+\nu_c(H),\qquad
 \nu_a^*(G)=r+\nu_c^*(H),\qquad
 \tau_a(G)=r+\tau_c(H).
\]
If \(X\cup J\) is independent, then for each \(\omega\in\{\nu,\nu^*,\tau\}\),
\[
 \omega_{a,X}(G)=\omega_{a,X\cup J}(G).
\]
Overlap between \(X\) and \(J\) is allowed.
\end{lemma}
\begin{proof}
All demand in \(P_J(Y)\) must be absorbed in \(Y\), giving necessity. Conversely, for \(U\subseteq N_G(J)\), set
\(Y=N_G(U)\cap J\). Every vertex of \(U\) has a neighbour in \(Y\) and none in \(J\setminus Y\), so
\(U\subseteq P_J(Y)\). Therefore 
\[
 a(U)\le a(P_J(Y))\le a(Y)=a(N_G(U)\cap J).
\]
These are the capacitated Hall inequalities. Replace each demand and capacity by its integral number of clones and apply Hall's theorem \cite{Hall}, obtaining the required matching.

That matching has \(r\) edges counted with multiplicity. Together with a residual matching, it gives the lower bound for each matching order. Every edge not wholly in \(H\) uses capacity in \(N_G(J)\), giving the upper bounds. A vertex cover has weight at least \(r\) on \(J\cup N_G(J)\), since it covers the saturating capacitated matching, and its intersection with \(H\) has weight at least \(\tau_c(H)\). The union of \(N_G(J)\) and a minimum residual cover attains this bound. This proves the three identities.

For persistence, let \(H_X=G\bs N_G[X]\) and restrict the saturating matching to those demands in \(N_G(J)\) which survive in \(H_X\). Their matched receivers cannot belong to \(X\), because a demand adjacent to \(X\) would have been removed. Nor can a receiver belong to \(N_G(X)\), since \(X\cup J\) is independent. The restricted matching therefore shows that \(J\setminus X\) is sufficient in \(H_X\). Apply the three identities in \(H_X\), followed by Lemma~\ref{lem:local}. This gives exactly the stated equality of the orders localized in \(X\) and \(X\cup J\).
\end{proof}

\begin{lemma}[Minimal blocks and collision components]\label{lem:collision}
A nonsingleton minimal block has only positive-weight vertices and contains no good vertex. Every minimal block is sufficient. For a minimal block \(D\) and \(\emptyset\ne Y\subsetneq D\),
\begin{equation}\label{eq:privatehall}
 a(Y)>a(P_D(Y)).
\end{equation}
If \(J\) is sufficient and an edge joins \(D\) to \(J\), then
\begin{equation}\label{eq:collision}
 D\subseteq N_G(J),\qquad
 a(D)=a(N_G(D)),\qquad
 a(N_G(D)\setminus J)=0.
\end{equation}
If \(D,J\) are both minimal blocks, at least one is nonsingleton, and an edge joins \(D\) to \(J\), then they are the two parts of a connected bipartite component of \(G[P]\), where \(P=\{v:a_v>0\}\). Their total weights are equal and they admit a capacitated matching saturating both parts. Every minimal block meeting this component or having an edge to it is either \(D\) or \(J\).
\end{lemma}
\begin{proof}
If a nonsingleton block \(D\) contained a zero-weight vertex \(z\), then \(D\setminus\{z\}\) would be nonempty, would have the same weight as \(D\), and would satisfy \(N_G(D\setminus\{z\})\subseteq N_G(D)\). Its defect would not exceed that of \(D\), contrary to minimality. A good vertex in a nonsingleton block would itself be a smaller block.

For \(\emptyset\ne Y\subsetneq D\), minimality gives
\[
 0<\ell_a(D\setminus Y)
   =\ell_a(D)-a(P_D(Y))+a(Y).
\]
Since \(\ell_a(D)\le0\), this proves \eqref{eq:privatehall}. The case \(Y=D\) of the private Hall inequalities is \(a(D)\ge a(N_G(D))\); the case \(Y=\emptyset\) is automatic. Lemma~\ref{lem:hall} therefore makes every minimal block sufficient.

For the collision assertion, put \(Y=D\cap N_G(J)\ne\emptyset\). Saturation of the demand on \(Y\) by \(J\) implies
\[
 a(Y)\le a(J\cap N_G(Y))\le a(P_D(Y)).
\]
For the second inequality, a vertex of \(J\) adjacent to \(Y\) cannot also be adjacent to \(D\setminus Y\), by the definition of \(Y\). Strict private Hall excludes a proper nonempty \(Y\), so \(Y=D\). Consequently
\[
 a(D)\le a(J\cap N_G(D))\le a(N_G(D))\le a(D).
\]
All inequalities are equalities, proving \eqref{eq:collision}. In particular, a collision of two independent sets as above forces them to be disjoint, since \(N_G(J)\cap J=\emptyset\).

Now assume that \(D,J\) are minimal blocks with an edge between them, and that \(D\) is nonsingleton. Its weights are positive. If \(J\) is a singleton, its good-vertex inequality and its positive neighbour force its weight to be positive as well; if it is nonsingleton, positivity was already proved. Applying \eqref{eq:collision} in both directions gives
\[
 N_G(D)\cap P=J,\qquad N_G(J)\cap P=D.
\]
Thus the two blocks are disjoint independent parts, closed in \(G[P]\), with equal total weights. Their sufficient matchings saturate both parts. Each connected component of this bipartite graph consequently has equal weight on its two parts. If there were more than one component, the part lying in \(D\) of one component would be a proper nonempty subset of \(D\) of defect zero, contradicting minimality. The component is connected.

To verify closure against a third minimal block \(E\), first suppose an edge joins \(E\) to \(D\). The block \(E\) has positive weights: this follows from the first part if it is nonsingleton, and from its positive neighbour and good inequality if it is a singleton. Applying \eqref{eq:collision} to \(E,D\) gives
\(E\subseteq N_G(D)\cap P=J\). Minimality of \(J\) implies \(E=J\). Interchanging \(D\) and \(J\) shows that an edge from \(E\) to \(J\) forces \(E=D\). Finally, if \(E\) meets \(D\), a common vertex has positive capacity and therefore has a neighbour in \(J\) in a saturating matching. Thus an edge joins \(E\) to \(J\), giving \(E=D\). The same argument for an intersection with \(J\) gives \(E=J\). This proves closure for both parts and all possible intersections.
\end{proof}

\begin{remark}
The edge hypothesis in the last assertion is necessary. For example, take two disjoint paths of length two, and give the vertices of each path the weights \(1,2,1\) in path order. The pair of leaves in each path is a nonsingleton minimal block: its weight and its neighbourhood weight are both two, whereas each individual leaf has defect one. These two blocks have no edge between them, and their union induces an edgeless graph; they do not form the two parts of a connected component.

The collision component is closed in \(G[P]\), not necessarily in \(G\). In particular, this lemma does not remove zero-weight vertices from a homology complex. A good zero-weight vertex has no positive-weight neighbour, since \(0\le a(N_G(v))\le a_v=0\). This observation will ensure separation in the original graph in Section~\ref{sec:upper}.
\end{remark}

\section{A finite relative resolution by columns}\label{sec:columns}

Write \(\mathcal{C}=\mathcal{C}(G,q,a;L)\), with \(a\ge0\). For \(R\subseteq V(G)\), let \(\mathcal{C}_R\) be the
subcomplex spanned by active faces contained in \(R\), and put \(Z=V(G)\setminus R\). For a set \(X\), let
\(\mathcal{C}[X]\) be the quotient of \(\mathcal{C}\) by the subcomplex spanned by faces not containing \(X\). Thus \(\mathcal{C}[\emptyset]=\mathcal{C}\), and \(\mathcal{C}[X]=0\) if \(X\) is not independent. These are
valid subcomplexes and quotient complexes: deleting a vertex preserves containment in \(R\), and preserves failure to contain \(X\). For \(X\subseteq Y\), the natural projection \(\mathcal{C}[X]\to\mathcal{C}[Y]\) is a chain map.

\begin{lemma}[Columns and the obstruction diagonal]\label{lem:columns}
For an independent \(X\), put \(r=a(N_G(X))\), \(H=G\bs N_G[X]\), \(p=q-r\), and \(c=a|_{V(H)}\). If \(p>0\), then
\begin{equation}\label{eq:columnshift}
 H_j(\mathcal{C}[X])
       \cong H^{j-|X|}_{\m_H}(L_p(H))_c^\vee.
\end{equation}
If \(X\) has no active coface, in particular if \(p\le0\), then \(\mathcal{C}[X]=0\). Define
\[
 \mathcal{D}^h_j=
 \bigoplus_{\substack{X\subseteq Z\\|X|=h+1}}
       \mathcal{C}[X]_j,\qquad h\ge0.
\]
Alternating projections define a horizontal differential \(\delta:\mathcal{D}^h_j\to\mathcal{D}^{h+1}_j\). If
\begin{equation}\label{eq:diagonal}
 H_{i+h}(\mathcal{D}^h)=0\qquad\text{for every }h\ge0,
\end{equation}
then the inclusion induces a surjection \(H_i(\mathcal{C}_R)\to H_i(\mathcal{C})\).
\end{lemma}
\begin{proof}
An active face containing \(X\) is of the form \(X\cup Y\), where \(Y\) is independent in \(H\). Lemma~\ref{lem:local} identifies its activity with activity in the residual module. Deleting a vertex of \(X\) gives zero in the quotient \(\mathcal{C}[X]\). After the index shift by \(|X|\) and the associated orientation signs, this quotient is exactly the residual complex \(\mathcal{C}(H,p,c;L)\). Formula \eqref{eq:relativecech} proves \eqref{eq:columnshift}.

For fixed \(j\), the augmented row 
\begin{equation}\label{eq:columnrow}
 0\longrightarrow(\mathcal{C}/\mathcal{C}_R)_j
 \longrightarrow\mathcal{D}^0_j
 \longrightarrow\mathcal{D}^1_j\longrightarrow\cdots
\end{equation}
is exact. To see this, decompose it by active faces. For an active face \(U\not\subseteq R\), its copies form the augmented cochain complex of the nonempty simplex on \(U\cap Z\), which is exact. A face contained in \(R\) contributes no summand.

The projections are chain maps, so \(\partial\delta=\delta\partial\). Give \(\mathcal{D}^h_j\) total index \(j-h\) and differential \(d=\partial+(-1)^j\delta\); this equality makes \(d^2=0\). Adjoin \(\mathcal{C}/\mathcal{C}_R\) as column \(h=-1\). The filtration by the finite set of vertical indices has the exact rows \eqref{eq:columnrow} as its associated graded complexes, so the augmented total complex is acyclic. Equivalently, it is, up to the usual signs on the shifted copy of \(\mathcal{C}/\mathcal{C}_R\), the mapping cone of the augmentation
\[
 \varepsilon:\mathcal{C}/\mathcal{C}_R
         \longrightarrow\Tot(\mathcal{D}).
\]
Hence \(\varepsilon\) is a quasi-isomorphism.

For completeness, the diagonal condition annihilates total homology in index \(i\) as follows. In the first nonzero column \(h\) of a total cycle of index \(i\), its component is a vertical cycle of index \(i+h\). By \eqref{eq:diagonal}, choose a vertical filling and subtract its total boundary. This eliminates the column and introduces a term only in the next column. There are finitely many columns, so iteration eliminates the cycle.
Thus \(H_i(\mathcal{C}/\mathcal{C}_R)=0\), and the long exact sequence of this quotient proves the claimed surjection.
\end{proof}

For the three families, use the following notation for the proposed upper bounds:
\begin{equation}\label{eq:budgettable}
\begin{array}{c|cc}
 L&b_L(q)&d_L(G,q)\\ \hline
 Q,\ R&2q-1&\alpha_{K,q}(G)\\
 N&2q&\beta_{K,q}(G).
\end{array}
\end{equation}
In particular, \(b_L(q-r)=b_L(q)-2r\) whenever \(q-r\ge1\).

\begin{lemma}[Inductive reduction to a retained set]\label{lem:surjection}
Let \(i\ge1\). Suppose that
\begin{equation}\label{eq:IH}
 |\gamma|+j\le b_L(p)+d_L(H,p)
\end{equation}
is known for every graph \(H\), every \(p\ge1\), every \(0\le j<i\), and every multidegree for which
\(H^j_{\m_H}(L_p(H))_\gamma\ne0\). Suppose that \(a\in\NN^{V(G)}\), \(L_q(G)\ne0\), and
\begin{equation}\label{eq:excess}
 |a|+i>b_L(q)+d_L(G,q).
\end{equation}
If \(R\) contains every good vertex and meets every nonsingleton minimal block having an active coface, then
\(H_i(\mathcal{C}_R)\to H_i(\mathcal{C})\) is surjective.
\end{lemma}
\begin{proof}
A nonzero entry in the obstruction diagonal of Lemma~\ref{lem:columns}, for a set \(X\subseteq Z\) with
\(|X|=h+1\), would give residual cohomology in index \(i+h-|X|=i-1\). The set \(X\) must be independent and have
an active coface. Set 
\[
 r=a(N_G(X)),\qquad H=G\bs N_G[X],\qquad
 p=q-r>0,\qquad c=a|_{V(H)}.
\]
Induction gives \(|c|+i-1\le b_L(p)+d_L(H,p)\). The residual cycle invariant is finite by Lemma~\ref{lem:profileexist}, and the same lemma gives \(d_L(H,p)\le d_L(G,q)\). Since \(|a|=a(X)+r+|c|\), it follows that
\[
 |a|+i\le b_L(q)+d_L(G,q)+a(X)-r+1.
\]
All quantities are integral. Comparing with the strict excess \eqref{eq:excess} forces \(a(X)\ge r\), or
\(\ell_a(X)\le0\). The nonempty independent set \(X\) therefore contains a minimal block. As \(X\subseteq Z\), it contains no good vertex, so that block is nonsingleton. The block has an active coface because \(X\) does. It must therefore meet \(R\), a contradiction. The entire obstruction diagonal vanishes, and Lemma~\ref{lem:columns} applies.
\end{proof}

\section{Upper bounds for the discrepancies}\label{sec:upper}

\begin{proposition}\label{prop:discrepancyupper}
With the conventions of Theorem~\ref{thm:discrepancies},
\[
 \reg Q_q(G),\ \reg R_q(G)\le2q-1+\aq(G),\qquad
 \reg N_q(G)\le2q+\bq(G).
\]
\end{proposition}

We prove the proposition after isolating five steps. The retained vertex set used below always retains its zero-weight vertices in the homology complex. Restriction to a positive support will be used only for explicit order calculations. A minimal block having an active coface need not itself be active.

\begin{lemma}[The cohomological index-zero bound]\label{lem:discrepancytorsion}
For every \(L\in\{Q,R,N\}\), graph \(G\), and \(q\ge1\),
\[
 H^0_{\m}(L_q(G))_a\ne0
 \quad\Rightarrow\quad
 a\ge0\ \text{ and }\ |a|\le b_L(q)+d_L(G,q).
\]
\end{lemma}
\begin{proof}
The zeroth local cohomology is a submodule of \(L_q(G)\), so its nonzero multidegrees are nonnegative. For \(B\), Lemma~\ref{lem:fracsocle} gives \(|a|\le2q-1\) and an admissible odd cycle; hence \(\aq(G)\ge0\).

For \(Q\), Lemma~\ref{lem:ordinarysocle} gives \(l\ge1\) pairwise codisjoint induced odd cycles and
\(|a|\le2q-2+l\). Each cycle is admissible for \(\mathcal{C}_q(G)\). The coneighbourhood of the first
contains an induced matching of \(l-1\) edges, one from each remaining cycle, precisely because the cycles are pairwise codisjoint. Thus \(\aq(G)\ge l-1\), which gives the asserted bound.

For \(N\), the same lemma gives \(l\ge2\), \(|a|\le2q-2+l\), and an admissible pair. The common coneighbourhood of that pair contains an induced matching of \(l-2\) edges. Therefore \(\bq(G)\ge l-2\), and again the desired inequality follows.
\end{proof}

\begin{lemma}[Block dichotomy and the retained set]\label{lem:blockdichotomy}
Assume the induction hypothesis \eqref{eq:IH}, the strict excess \eqref{eq:excess}, and
\(H_i(\mathcal{C}(G,q,a;L))\ne0\), with \(i\ge1\) and \(a\ge0\). Let \(\mathscr{B}\) be the family of nonsingleton
minimal blocks having an active coface, and let \(\mathscr{G}\) be the set of good vertices. Then every member of
\(\mathscr{B}\) belongs to a connected bipartite component of \(G[P]\) whose two parts are minimal blocks of equal weight admitting a matching saturating both parts. Here \(P=\{v:a_v>0\}\).

Take the distinct components so obtained, retain the endpoints of one edge in each, and retain all vertices of \(\mathscr{G}\). Call the resulting set \(R\). Each chosen component meets \(R\) exactly in its two retained endpoints; \(R\) meets every member of \(\mathscr{B}\); and \(H_i(\mathcal{C}_R)\to H_i(\mathcal{C})\) is surjective.
\end{lemma}
\begin{proof}
Suppose first that some \(D\in\mathscr{B}\) has no edge to any other member of \(\mathscr{B}\) and no edge to any good vertex. Let \(R_{\mathrm{all}}\) be the union of the members of \(\mathscr{B}\) and the good vertices. The blocks may intersect, but no edge joins \(D\) to any of these other blocks, and \(D\) itself is independent and contains no good vertex. Consequently \(X\cup D\) is independent for every independent
\(X\subseteq R_{\mathrm{all}}\).

By sufficiency and persistence in Lemma~\ref{lem:hall}, all three orders localized in \(X\) and \(X\cup D\) agree. Fix \(v\in D\). Monotonicity under localization then gives the same orders at the intermediate set \(X\cup\{v\}\). Thus adding \(v\) preserves membership in each ideal defining the relative complex on \(R_{\mathrm{all}}\). With the vertex \(v\) first in the orientation order, the usual cone operator adds \(v\) to a face not containing it and sends a face containing it to zero. It descends to the relative complex
because it preserves the inactive subcomplex, and it satisfies \(\partial h+h\partial=\mathrm{id}\). Therefore
\(\mathcal{C}_{R_{\mathrm{all}}}\) is contractible. Lemma~\ref{lem:surjection} makes its homology surject onto
\(H_i(\mathcal{C})\ne0\), a contradiction.

It follows that each member of \(\mathscr{B}\) has an edge to another such block or to a good singleton. The corrected collision assertion, Lemma~\ref{lem:collision}, applies with this edge hypothesis and gives the stated balanced bipartite component. Both of its parts are minimal blocks, and no third minimal block meets it or has an edge to it.

If a good vertex lies in one of these components, its singleton is a minimal block and hence must be one entire part of the component. It is then an endpoint of every edge in the component, so it is already among the two retained endpoints. An exterior positive good vertex has no edge to the component, since it is a component of \(G[P]\). A zero-weight good vertex has no positive neighbour. These observations prove that each chosen component meets \(R\) exactly in its two retained endpoints. Every member of \(\mathscr{B}\) is an
entire part of one of these components, so \(R\) meets every such block. Lemma~\ref{lem:surjection} gives the final surjectivity assertion.
\end{proof}

\begin{lemma}[Orders and homology on the retained set]\label{lem:retainedorders}
Let \(R\) be the retained set from Lemma~\ref{lem:blockdichotomy}. For every independent
\(X\subseteq R\) and every
\(\omega\in\{\nu,\nu^*,\tau\}\),
\[
 \omega_{a,X}(G)=\omega_a(G).
\]
Thus \(\mathcal{C}_R=0\) if the empty face is inactive, whereas if the empty face is active,
\[
 \mathcal{C}_R=\widetilde C_{\bullet-1}(\Ind(G[R]);K).
\]
Under the hypotheses of Lemma~\ref{lem:blockdichotomy}, the second case holds and
\begin{equation}\label{eq:retainedrho}
 \HH_{i-1}(\Ind(G[R]);K)\ne0,
 \qquad \rh(G[R])\ge i.
\end{equation}
\end{lemma}
\begin{proof}
Consider one chosen positive component, with bipartition \(U,W\), common weight \(m\), and a capacitated matching saturating both parts. Its three orders are all \(m\). Only one of its two retained endpoints can belong to an independent \(X\). Suppose this endpoint is \(v\in U\), and put \(r_v=a(N_G(v)\cap W)\). After deleting the closed neighbourhood of \(v\), the surviving part of \(W\) has weight \(m-r_v\). Restrict the saturating matching to this surviving part. It still saturates that part and does not use \(v\), because its vertices are not adjacent to \(v\). The surviving part of \(W\) is also a vertex cover of the residual positive component. Hence each of its three orders equals \(m-r_v\), and localization at \(v\) contributes
\[
 r_v+(m-r_v)=m.
\]
The argument is symmetric for an endpoint in \(W\).

The chosen components are distinct components of \(G[P]\). After ignoring zero-capacity vertices for these order calculations, their contributions add and they have no positive neighbour outside themselves. Therefore localizing in the chosen endpoints belonging to \(X\) preserves all three global orders. Any remaining vertex of \(X\) is good. Its singleton is sufficient, so it may now be localized one at a time using the persistence statement of Lemma~\ref{lem:hall}; the union of the inverted vertices remains independent. This proves the
order identities, including for zero-weight good vertices.

All independent faces of \(G[R]\) consequently have exactly the same activity as the empty face. No nonindependent face is active. These statements give the two descriptions of \(\mathcal{C}_R\). Its homology surjects onto the nonzero \(H_i(\mathcal{C})\) by Lemma~\ref{lem:blockdichotomy}, so \(\mathcal{C}_R\ne0\) and its homology in index \(i\) is nonzero. Formula~\eqref{eq:hochster} now gives \eqref{eq:retainedrho}. In this homology calculation, all retained zero-weight vertices remain in \(R\).
\end{proof}

\begin{lemma}[Separation and a torsion residual]\label{lem:torsionseparation}
Under the hypotheses of Lemma~\ref{lem:blockdichotomy}, there are an induced graph \(H\subseteq G\), codisjoint to \(G[R]\) in the original graph \(G\), a level \(1\le p\le q\), and a vector \(c\ge0\), such that
\[
 H^0_{\m_H}(L_p(H))_c\ne0,
 \qquad |a|\le2(q-p)+|c|.
\]
\end{lemma}
\begin{proof}
If positive good vertices \(u,v\) are adjacent, then
\[
 a_u\ge a(N_G(u))\ge a_v
     \ge a(N_G(v))\ge a_u.
\]
Equality holds throughout. Thus \(a_u=a_v\) and neither vertex has another positive neighbour: they form a balanced \(K_2\)-component of \(G[P]\). An exterior positive good vertex with no positive good neighbour would be isolated in \(G[R]\), because it has no edge to a retained positive component and no edge to a good zero-weight vertex. An isolated vertex makes the independence complex a cone, contradicting \eqref{eq:retainedrho}. All exterior positive good vertices therefore occur in the balanced pairs just
described.

Include these pairs in the collection of components to be removed. Denote their bipartitions by \(U_j,W_j\), their common weights by \(m_j\), and set
\[
 r_0=\sum_jm_j,\qquad X_0=\bigcup_jU_j,\qquad
 P_0=P\setminus\bigcup_j(U_j\cup W_j),\qquad
 a_0=a|_{P_0}.
\]
All these components are closed in \(G[P]\), and every vertex in either part has a positive neighbour in the other part, since its capacity is saturated. Hence
\[
 a(X_0)=a(N_G(X_0))=r_0,
 \qquad |a|=2r_0+a(P_0).
\]
Every positive vertex of \(R\) lies in a removed component. Every zero-weight vertex of \(R\) is good and has no positive neighbour. It follows that \(P_0\) is disjoint from \(R\) and has no edge to \(R\) in \(G\). Also, no vertex of \(P_0\) is good.

We next justify passage to \(G[P_0]\) solely by order identities. For \(\omega\in\{\nu,\nu^*,\tau\}\), the decomposition of the positive support and the balanced contributions give
\begin{equation}\label{eq:positiveresidualorders}
 \omega_a(G)=r_0+\omega_{a_0}(G[P_0]).
\end{equation}
By Lemma~\ref{lem:retainedorders}, the empty face is active. Subtracting \(r_0\) from the two relevant membership thresholds therefore shows that \([x^{a_0}]\) is a nonzero class in \(L_{q-r_0}(G[P_0])\). Necessarily \(q-r_0>0\), since otherwise even the ordinary denominator in \eqref{eq:positiveresidualorders} would contain \(x^a\). This is a statement about the displayed degree components; it does not assert a module morphism obtained by deleting zero-weight variables.

The required compatibility with active faces is equally explicit. For every independent \(Y\subseteq P_0\), the
set \(X_0\cup Y\) is independent in \(G\). Its positive neighbours outside \(P_0\) lie exactly in the removed opposite parts. Any other neighbours deleted from \(G\) have weight zero. Applying Lemma~\ref{lem:local} and deleting zero capacities only when evaluating the residual orders gives
\begin{equation}\label{eq:liftedpositiveorders}
 \omega_{a,X_0\cup Y}(G)
       =r_0+\omega_{a_0,Y}(G[P_0]),
 \qquad \omega\in\{\nu,\nu^*,\tau\}.
\end{equation}
Consequently \(Y\) is active in \(G[P_0]\) at level \(q-r_0\) if and only if \(X_0\cup Y\) is active in \(G\)
at level \(q\).

Choose a maximal active face \(Y\) in that nonzero degree component on \(G[P_0]\), and put
\[
 r_1=a(N_{G[P_0]}(Y)),\qquad
 H=G[P_0]-N_{G[P_0]}[Y],\qquad
 c=a|_{V(H)},\qquad p=q-r_0-r_1.
\]
Lemma~\ref{lem:local} gives \(p>0\) and a nonzero class in
\(H^0_{\m_H}(L_p(H))_c\).

If \(Y\ne\emptyset\), then \(a(Y)<r_1\). Otherwise, since \(Y\) has no positive neighbour outside \(P_0\),
its defect in \(G\) would satisfy \(\ell_a(Y)=r_1-a(Y)\le0\). It would contain a minimal block \(D\) of the original graph. The block would be nonsingleton because \(P_0\) contains no good vertex. By
\eqref{eq:liftedpositiveorders}, the set \(X_0\cup Y\) is an original active face, so \(D\in\mathscr{B}\). But every member of \(\mathscr{B}\) belongs to one of the removed components, contrary to \(D\subseteq P_0\). For
\(Y=\emptyset\), both \(a(Y)\) and \(r_1\) are zero. Thus
\begin{equation}\label{eq:massbudget}
 |a|=2r_0+a(Y)+r_1+|c|
       \le2(r_0+r_1)+|c|=2(q-p)+|c|.
\end{equation}
Finally, \(H\) is induced on a subset of \(P_0\), already proved codisjoint to \(R\) in \(G\). Every cycle later
obtained from a socle multiple in \(H\) stays inside this graph. Hence this codisjointness, and not merely separation after deleting zeros, is available for the final estimates.
\end{proof}

\begin{lemma}[The three final estimates]\label{lem:discrepancyclosing}
Suppose \(a\ge0\), \(1\le p\le q\), and \(i\ge0\). Let \(G[R]\) and \(H\) be codisjoint induced subgraphs
of \(G\), with \(\rh(G[R])\ge i\), and suppose
\[
 H^0_{\m_H}(L_p(H))_c\ne0,\qquad
 |a|\le2(q-p)+|c|.
\]
Then \(|a|+i\le b_L(q)+d_L(G,q)\).
\end{lemma}
\begin{proof}
For \(L=Q\), Lemma~\ref{lem:ordinarysocle} produces \(l\ge1\) pairwise codisjoint induced odd cycles in
\(H\), each of length at most \(2p-1\), and \(|c|\le2p-2+l\). Thus \(|a|\le2q-2+l\). The coneighbourhood in \(G\) of the first cycle contains the induced disjoint union of \(G[R]\) and \(l-1\) edges, one from each of the other cycles. The cycle is admissible for \(\mathcal{C}_q(G)\), and \eqref{eq:hochster} and additivity on disjoint unions give
\[
 \aq(G)\ge\rh(G[R])+l-1\ge i+l-1.
\]
Consequently \(|a|+i\le2q-1+\aq(G)\).

For \(L=R\), Lemma~\ref{lem:fracsocle} gives \(|c|\le2p-1\) and an induced odd cycle in \(H\) of length at most \(2p-1\). Hence \(|a|\le2q-1\), and the coneighbourhood of this cycle contains \(G[R]\). It follows that \(\aq(G)\ge\rh(G[R])\ge i\), proving the same bound.

For \(L=N\), Lemma~\ref{lem:ordinarysocle} gives \(l\ge2\), \(|c|\le2p-2+l\), and a codisjoint pair
of cycles of total length at most \(2p\le2q\). Their common coneighbourhood in \(G\) contains the
induced disjoint union of \(G[R]\) and \(l-2\) edges. Thus
\[
 |a|\le2q-2+l,\qquad
 \bq(G)\ge\rh(G[R])+l-2\ge i+l-2,
\]
which gives \(|a|+i\le2q+\bq(G)\).
\end{proof}

\begin{proof}[Proof of Proposition~\ref{prop:discrepancyupper}]
Fix \(L\in\{Q,R,N\}\), with the notation in \eqref{eq:budgettable}. We prove \eqref{eq:IH} by induction
on the cohomological index, simultaneously for every finite graph, every positive level, and every multidegree. No regularity formula for an ideal is used. When \(L_q(G)=0\), the bound is automatic. Otherwise the relevant cycle invariant is finite by Lemma~\ref{lem:profileexist}. The case of index zero is Lemma~\ref{lem:discrepancytorsion}.

Let \(i\ge1\) and assume the assertion in all smaller nonnegative indices. Suppose
\(H^i_{\m}(L_q(G))_\gamma\ne0\). If \(\eta=\{v:\gamma_v<0\}\) is nonempty, Lemma~\ref{lem:negativecech} makes \(\eta\) independent and gives, with
\[
 H=G\bs N_G[\eta],\qquad r=\gamma(N_G(\eta)),\qquad
 c=\gamma|_{V(H)},\qquad p=q-r,
\]
a nonzero residual cohomology component in index \(i'=i-|\eta|\). Nonvanishing implies \(p>0\) and
\(0\le i'<i\). Since every negative coordinate is at most \(-1\),
\[
 |\gamma|+i
 =\gamma(\eta)+|\eta|+r+|c|+i'
 \le r+|c|+i'.
\]
Induction and Lemma~\ref{lem:profileexist} then give
\begin{align*}
 |\gamma|+i
 &\le r+b_L(q-r)+d_L(H,q-r)\\
 &\le b_L(q)-r+d_L(G,q)
 \le b_L(q)+d_L(G,q).
\end{align*}

It remains to treat \(\gamma=a\ge0\). If the desired bound failed, \eqref{eq:relativecech} would give
\(H_i(\mathcal{C}(G,q,a;L))\ne0\) together with the strict excess \eqref{eq:excess}. Lemma~\ref{lem:blockdichotomy} constructs the retained set \(R\). Lemma~\ref{lem:retainedorders} gives
\(\rh(G[R])\ge i\), and Lemma~\ref{lem:torsionseparation} provides a codisjoint torsion residual satisfying the required total-weight bound. Lemma~\ref{lem:discrepancyclosing} then yields \(|a|+i\le b_L(q)+d_L(G,q)\), contradicting the strict excess. The induction is complete. Taking the maximum in \eqref{eq:reglocal} proves the proposition.
\end{proof}

\section{Lower bounds for discrepancies}\label{sec:discrepancylower}

\begin{proposition}[A single odd cycle]\label{prop:QBlower}
If \(\mathcal{C}_q(G)\ne\emptyset\), then
\[
 \reg Q_q(G)\ge2q-1+\aq(G)\quad\text{ and }\quad\reg R_q(G)\ge2q-1+\aq(G).
\]
\end{proposition}
\begin{proof}
Choose a cycle \(C\in\mathcal{C}_q(G)\) realizing \(\aq(G)=d\), with length \(2r+1\). Because \(2r+1\leq 2q-1\), it holds that \(t:=q-r-1\ge0\). By Hochster's formula, choose \(W_0\) in the coneighbourhood of \(C\) such that \(\HH_{d-1}(\Ind(G[W_0]);K)\ne0\); choosing \(W_0=\emptyset\) when \(d=0\). The graph \(H_0=G[V(C)\cup W_0]=C\sqcup G[W_0]\) is induced. Choose an edge \(uv\) of \(C\). Give every cycle vertex weight one, add \(t\) at \(u\) and \(v\), and give \(W_0\) weight zero.
The resulting vector \(a\) satisfies
\[
 |a|=2q-1,\quad
 \nu_a(H_0)=q-1,\quad
 \nu_a^*(H_0)=q-\tfrac12,\quad
 \tau_a(H_0)\ge q.
\]
Indeed, a matching of \(r\) cycle edges, together with \(t\) copies of \(uv\) attains the maximum integral
value allowed by the total mass. Half a unit on each cycle edge, together with those copies, attains half the total mass fractionally. Every cycle cover uses at least \(r+1\) vertices and at least one endpoint of \(uv\), so its weight is at least \(r+1+t=q\).

Inverting any cycle vertex \(w\) permits an integral matching of \(q\) edges. At base weights use both edges
incident to \(w\) and a perfect matching of the path on the remaining \(2r-2\) vertices. This gives \(r+1\) edges; add the \(t\) copies of \(uv\). Every vertex other than the inverted \(w\) has base incidence one. Adding the \(t\) copies raises the incidences at the two selected endpoints to \(1+t\), unless one is inverted and has
unlimited capacity. This proves the finite-capacity assertion whether or not \(w\) is an endpoint of \(uv\).
Hence a face containing a cycle vertex is inactive. Localizing an independent set in \(W_0\) preserves the
orders, since its weights and its neighbour weights are zero and it is codisjoint to \(C\). A nonindependent set inverts an edge. Therefore
\[
 \Delta_a(A_q(H_0))=\Delta_a(B_q(H_0))=\Ind(G[W_0])\quad\text{ and }\quad \Delta_a(S_q(H_0))=\void.
\]
The relative complexes give nonzero \(H^d_{\m_{H_0}}(Q_q(H_0))_a\) and \(H^d_{\m_{H_0}}(R_q(H_0))_a\).
Both contribute \(|a|+d=2q-1+d\). Lemma~\ref{lem:restriction} transports these bounds to \(G\).
\end{proof}

\begin{proposition}[Two codisjoint odd cycles]\label{prop:Nlower}
If \(\mathcal{P}_q(G)\ne\emptyset\), then
\[
 \reg N_q(G)\ge2q+\bq(G).
\]
\end{proposition}
\begin{proof}
Choose in \(\mathcal{P}_q(G)\) a pair of circles \((C_1,C_2)\) realizing \(\bq(G)=d\), of lengths \(2r+1\) and \(2s+1\), respectively, and put \(t=q-r-s-1\ge0\). Choose a homological witness \(W_0\) in the common coneighbourhood, again allowing \(W_0=\emptyset\). On the induced graph \(H_0=C_1\sqcup C_2\sqcup G[W_0]\), assign weight one to every cycle vertex, add \(t\) at the endpoints of an edge of \(C_1\), and assign weight zero to \(W_0\). Then
\[
 |a|=2q,\qquad \nu_a(H_0)=q-1,\qquad \nu_a^*(H_0)=q.
\]
The integral optima of the two odd-mass components are \(r+t\) and \(s\); the matchings described in
Proposition~\ref{prop:QBlower} attain them. Half a unit on every cycle edge, with the additional copies on the selected edge, attains the full fractional semimass. Inverting any cycle vertex allows one additional
integral edge in its component, reaching the threshold \(q\). No claim about the exact larger localized
optimum is needed. Independent localizations in \(W_0\) do not change the orders. Thus
\[
 \Delta_a(A_q(H_0))=\Ind(G[W_0])\quad\text{ and }\quad\Delta_a(B_q(H_0))=\void.
\]
It follows that \(H^d_{\m_{H_0}}(N_q(H_0))_a\ne0\), contributing \(2q+d\). Induced restriction completes the proof.
\end{proof}

\begin{proof}[Proof of Theorem~\ref{thm:discrepancies}]
If \(\mathcal{C}_q(G)\ne\emptyset\), then by Propositions \ref{prop:discrepancyupper} and \ref{prop:QBlower}, \(\reg Q_q=\reg R_q=2q-1+\aq(G)\). If \(\mathcal{P}_q(G)\ne\emptyset\), then by Propositions \ref{prop:discrepancyupper} and \ref{prop:Nlower}, \(\reg N_q=2q+\bq(G)\). 
Lemma~\ref{lem:profileexist} makes the module zero when that family is empty. Conversely, the displayed witnesses make it nonzero when the family is nonempty. This also proves the stated vanishing equivalences.
\end{proof}

\section{The comparison theorem}\label{sec:comparison}

\begin{theorem}\label{thm:comparison}
For every simple graph \(G\), every field \(K\), and every \(q\ge1\),
\[
 \reg A_q(G)=\reg B_q(G)=\reg S_q(G).
\]
\end{theorem}
\begin{proof}
For an edgeless graph all three ideals are zero. Suppose then \(G\) has at least one edge. If \(\mathcal{C}_q(G)=\emptyset\), then, by Theorem~\ref{thm:discrepancies}, \(Q_q=R_q=0\), so the three ideals coincide. Otherwise, 
\begin{align}\label{eqn:strictinequality}
 \reg Q_q=\reg R_q&=2q-1+\aq(G) & \text{Theorem~\ref{thm:discrepancies}}\nonumber\\
 &\le2q-1+\sg(G) & \text{Lemma~\ref{lem:profileexist}}\nonumber\\
 &<\reg S_q. & \text{Proposition~\ref{prop:commonlower}}
 \end{align}
For \(J=A_q\) and \(J=B_q\), apply the regularity inequalities \cite[Cor. 20.19]{Eisenbud} to the sequence
\[
 0\longrightarrow J\longrightarrow S_q\longrightarrow S_q/J\longrightarrow0
\]
to obtain
\[
 \reg J\le\max\{\reg S_q,\reg(S_q/J)+1\}
\]
and
\[
 \reg S_q\le\max\{\reg J,\reg(S_q/J)\}.
\]
The strict inequality (\ref{eqn:strictinequality}) implies \(\reg(S_q/J)+1\leq\reg S_q\) and \(\reg(S_q/J)\leq \reg J\), which forces \(\reg J=\reg S_q\).
\end{proof}

\begin{proof}[Proof of Theorem~\ref{thm:universal}]\label{Thm:1.1}
The proof follows directly from Theorems~\ref{thm:symbolic} and \ref{thm:comparison}.
\end{proof}

\smallskip\noindent\textbf{AI Statement}

\medskip\noindent Authors used AI tools (ChatGPT) to assist in mathematical exploration, search for related theoretical results, and checking formulas vs examples. Key questions were contributed by the authors.

\end{document}